\documentclass[ASNA,twocolumn]{USG}
\usepackage{anyfontsize}
\usepackage{colortbl}
\usepackage{xcolor}

\graphicspath{{./images/}{./figs/}}
\usepackage{tikz}
\usetikzlibrary{arrows.meta,calc}

\articletype{RESEARCH ARTICLE}

\journal{Preprint}
\volume{0}
\copyyear{2026}
\startpage{1}
\articledoi{10.1002/acs.0000} 

\makeatletter
\patchcmd{\oddfoot@titlepage@box}{\href{https://doi.org/\thearticledoi}{https://doi.org/\thearticledoi}}{\mbox{}}{}{\ClassWarning{USG}{DOI patch failed}}
\makeatother

\makeatletter
\def\@@articletype{%
  \rule[-4\@p@t]{4\@p@t}{15\@p@t}%
  {\arttypefont\bf\uppercase{\letterspace to 1.15\naturalwidth{\@articletype}}}%
}
\makeatother

\makeatletter
\renewenvironment{biography}[2]{\vskip5\@p@t
\def\author##1{\textbf{##1}}%
\def\@authorfig{{#1}}%
\setbox\@authorfigbox=\hbox{#1}%
\@authorfigboxdim=\wd\@authorfigbox
\advance\@authorfigboxdim by -9\@p@t 
\wraplines=10
\noindent{%
\ifx\@authorfig\@empty\else\unskip
\begin{wrapfigure}[\wraplines]{l}[0\@p@t]{\@authorfigboxdim}%
\vskip-17\@p@t
\hbox to\@authorfigboxdim{\@authorfig\hss}
\end{wrapfigure}%
\fi
#2\par}}{\par\addvspace{6\@p@t plus2\@p@t minus1\@p@t}}
\makeatother

\makeatletter
\patchcmd{\@maketitle}{\includegraphics[width=26.5mm]{Wiley_logo.eps}}{}{}{\ClassWarning{USG}{logo patch failed}}
\makeatother

\providecommand{\R}{\mathbb{R}}
\newcommand{\bth}{\bar{\theta}}
\newcommand{\bom}{\bar{\omega}}
\newcommand{\bze}{\bar{\zeta}}
\newcommand{\tth}{\tilde{\theta}}
\newcommand{\Mth}{M_{\theta}}
\newcommand{\dbar}{\bar{d}_{1}}
\newcommand{\dfb}{\bar{d}_{f}}
\newcommand{\xb}{\bar{x}}
\providecommand{\sgn}{\mathrm{sgn}}

\begin{document}

\title{Disturbance Attenuation in Output-Feedback Binary Model Reference Adaptive Control of Arbitrary Relative Degree}

\author[1]{Victor Hugo Pereira Rodrigues}
\author[1]{Tiago Roux Oliveira}

\authormark{RODRIGUES and OLIVEIRA}
\titlemark{DISTURBANCE ATTENUATION IN OUTPUT-FEEDBACK B-MRAC OF ARBITRARY RELATIVE DEGREE}

\address[1]{\orgdiv{Department of Electronics and Telecommunication Engineering (DETEL), }\orgname{State University of Rio de Janeiro (UERJ), }%
\orgaddress{\state{Rio de Janeiro, }\country{Brazil}}}

\corres{Victor Hugo Pereira Rodrigues (\email{victor.rodrigues@uerj.br})}

\fundingInfo{Coordena{\c c}{\~a}o de Aperfei{\c c}oamento de Pessoal de N{\'i}vel Superior -- Brasil (CAPES), Finance Code 001; Conselho Nacional de Desenvolvimento Cient{\'i}fico e Tecnol{\'o}gico (CNPq); Funda{\c c}{\~a}o de Amparo {\`a} Pesquisa do Estado do Rio de Janeiro (FAPERJ).}

\keywords{binary adaptive control | disturbance attenuation | high-order tuner | model reference adaptive control | output feedback | parameter projection | relative degree}

\abstract[ABSTRACT]{Binary model reference adaptive control (B-MRAC) combines parameter projection with a high adaptation gain, which links adaptive and sliding mode control. This paper quantifies how the adaptation gain $\gamma$ attenuates a matched input disturbance for uncertain plants of arbitrary order and arbitrary relative degree $\rho$, using output feedback only. The disturbance is treated as a time-varying parameter; it is assumed bounded, with a bounded derivative required only for $\rho=1$. For $\rho\geq2$ a high-order tuner, a chain of $\rho-1$ first-order filters acting on the parameter vector, makes the control law implementable without derivatives of the output. An exact scalar error equation is derived and it is proved that the tracking error is bounded by an exponentially decaying transient plus a residual of order $\gamma^{-1/2}$. The tuner gain and, for $\rho\geq2$, the residual bound are explicit in terms of design constants, an upper bound on the high-frequency gain and the projection radius; the asymptotic time-averaged squared error is bounded by a term of order $\gamma^{-1}$, and absolutely continuous disturbances with integrable derivative are rejected exactly. The first-order plant is obtained as a corollary, and for relative degree two a second corollary dispenses with the tuner. Examples show that the order $\gamma^{-1/2}$ is attained for relative degree one and for relative degree two without tuner, that the residual error is not monotone in $\gamma$, and that in a relative-degree-three example sinusoidal disturbances give the better order $\gamma^{-1}$; sharpness for $\rho\geq3$ is left open. The price of a high gain for $\rho\geq2$ is the control effort: in a relative-degree-three simulation its peak grows approximately as $\gamma^{2}$, and as $\gamma$ when the reference model is initialized to cancel the initial error.}

\maketitle

\section{Introduction}\label{sec:intro}

Model reference adaptive control (MRAC) of linear plants by output feedback is a mature subject \cite{NA:1989,IS:1996,B:2014}. Two of its limitations nevertheless remain under study: the transient behaviour, which the classical stability theory does not quantify, and the effect of disturbances on the tracking error. Raising the adaptation gain is the obvious way of acting on both, and its price is well documented. Fast adaptation makes the adaptive law stiff and reduces the robustness to unmodeled dynamics \cite{IANJROB:2014}, and whether it brings a real benefit depends on the controller architecture, as the comparison between MRAC and $\mathcal{L}_{1}$ adaptive controllers in \cite{KHA:2014} and the discussion in \cite{HBN:2014} show. Quantitative performance results are available mostly for state feedback or for modified architectures. Robust adaptive designs based on projection and on a dead zone were compared with respect to a worst-case transient cost in \cite{SF:2004}. For Morse's dynamic certainty equivalence controller, directly computable $\mathcal{L}_{2}$ and $\mathcal{L}_{\infty}$ bounds on the tracking error were obtained in \cite{DI:1995}, where an adaptive gain inserted in the tuner attenuates the effect of the parametric uncertainty on those bounds.

Variable structure control offers another route to robustness. In the variable structure MRAC (VS-MRAC) the parameter adaptation is replaced by signal synthesis with relays; for plants of arbitrary relative degree, and using only input and output measurements, this gives global exponential stability with respect to a small residual set together with a systematic design for the rejection of external disturbances \cite{HLA:1997}. Output-feedback sliding mode tracking controllers of the same family were extended to uncertain nonlinear plants of arbitrary relative degree with unknown control direction \cite{OPNH:2007} and to global exact tracking for uncertain multivariable linear plants \cite{NPOH:2014}, and exact differentiators based on higher-order sliding modes \cite{L:2003} led to multivariable output-feedback unit vector controllers \cite{ORBF:2019}. In all these schemes the robustness is obtained with a discontinuous control signal, or with a continuous approximation of it, and chattering in the presence of unmodeled dynamics becomes an issue; its avoidance was studied with a Nyquist criterion for observer-based sliding mode control with parasitics \cite{HCCLNOP:2024} and with smooth sliding control \cite{OHN:2022}.

Binary model reference adaptive control (B-MRAC) lies between the two approaches. It was introduced in \cite{HC:1990} and analysed for plants of arbitrary relative degree in \cite{HC:1994} as a way of improving the transient behaviour of gradient-based adaptive controllers. It keeps the structure of the classical MRAC and uses no relay in the control law, but the parameter vector is confined to a ball by projection and the adaptation gain is taken large. As the gain increases, a formal limiting argument relates the controller to a sliding mode (unit vector) control law \cite{YNCH:2012,HBN:2014}. Robustness with respect to unmodeled dynamics was studied in \cite{CH:1991,OPN:2016}, the latter also for unknown sign of the high-frequency gain; multivariable extensions were given in \cite{ORBF:2019,TOCL:2021}, and an application to inertially stabilized platforms in \cite{BORF:2022}.

Because the limiting sliding mode law rejects matched disturbances exactly, one expects the effect of an input disturbance on the B-MRAC tracking error to vanish as the adaptation gain $\gamma$ grows. Bounds in which the residual error is of the order of the disturbance amplitude do not capture this. Adaptive schemes that reject disturbances asymptotically are available; for instance, command following and disturbance rejection were obtained in \cite{HB:2007} for minimum-phase plants of unknown relative degree with a high-gain compensator and a parameter-monotonic adaptive law. The question addressed here is of a different kind: the disturbance is only assumed to be bounded (with bounded derivative when the relative degree is one), the gain is fixed, and one asks how the residual error scales with it. A preliminary study of this question, restricted to first-order plants, was presented in \cite{RHO:2022}; the present paper replaces that analysis by bounds that hold for any relative degree with output feedback only, and examines whether their order in $\gamma$ is attained.

That a projection-based adaptive law with a high gain leaves a residual error of order $\gamma^{-1/2}$ is known in other settings. With state feedback, performance bounds that improve as the adaptation gain increases are the basis of $\mathcal{L}_{1}$ adaptive control for plants with time-varying parameters and bounded disturbances \cite{CH:2008}, and for MRAC with a modified reference model and bounded disturbances the tracking error bound contains a term that decreases as $\gamma^{-1/2}$ for several robust adaptive laws, projection included \cite{SK:2010}. An $\mathcal{L}_{1}$ output-feedback design for arbitrary relative degree gives a bound of the same order with respect to a filtered reference system; it uses a known nominal model, a predictor and a low-pass filter in the control channel \cite{LCH:2019}. The present paper establishes this order for the B-MRAC in its classical output-feedback form, with unknown plant parameters, no predictor and no input filter, and with the error measured against the reference model itself; it complements the bound with a time-averaged estimate of order $\gamma^{-1}$, with conditions for exact rejection, and with examples showing when the order $\gamma^{-1/2}$ is attained.

For relative degree one the reference model can be strictly positive real (SPR) and a Lyapunov argument is available. For relative degree $\rho\geq2$ the classical remedy is to write the control as $u=L(s)[v]$, with $L$ a polynomial of degree $\rho-1$ such that $M(s)L(s)$ is SPR. For $\rho=2$ and $v=\bth^{T}\bze$ this needs only $\dot{\bth}$, which is available \cite{NA:1989,IS:1996}; for $\rho\geq3$ it needs higher derivatives of $\bth$, which with a gradient law depend on derivatives of the output error. High-order tuners \cite{M:1992} remove this obstacle by passing the parameter vector through a chain of filters with nonlinear damping. A robust tuner of simplified structure was proposed in \cite{N:1999}, the performance bounds of \cite{DI:1995} rely on a tuner of this type, and the idea has regained attention recently, both as a source of accelerated learning algorithms \cite{GABLG:2021} and in redesigns of MRAC and of least-squares MRAC \cite{C:2022,C:2024}. Here such a tuner is combined with projection and a disturbance channel, and the dependence of the tracking error on $\gamma$ is tracked through the whole chain. The plant parameters are unknown; the design needs only the projection radius of (A6) and, when a tuner is present, an upper bound on the high-frequency gain. The contributions are the following.
\begin{itemize}
\item An output-feedback controller for arbitrary relative degree that uses no derivative of the output, an exact error equation (Lemmas~\ref{lem:errg} and \ref{lem:scalar}), and a bound consisting of an exponentially decaying transient and a residual of order $\gamma^{-1/2}$ (Theorem~\ref{thm:gen}). The admissible tuner gain and a computable residual bound depend only on known quantities (Remark~\ref{rem:comp}). For $\rho\geq2$ the disturbance only needs to be bounded; for $\rho=1$ its derivative must be bounded.
\item Two corollaries: the first-order plant, with and without parametric uncertainty (Corollary~\ref{cor:scalar}), and relative degree two without tuner (Corollary~\ref{cor:rd2}).
\item Three examples (Propositions~\ref{prop:sin}--\ref{prop:sin3}). They show that the order $\gamma^{-1/2}$ is attained for $\rho=1$ and for $\rho=2$ without tuner, that a sinusoid of fixed frequency gives an error of order $\gamma^{-1}$ only for large enough gains, and that the residual error is not monotone in $\gamma$. For $\rho=3$ with the tuner the worst sinusoid gives order $\gamma^{-1}$; whether Theorem~\ref{thm:gen} can be improved for $\rho\geq3$ is open.
\item An account of the limitations: the bounds are conservative, the guaranteed convergence rate saturates as $\gamma$ grows, and for $\rho\geq2$ the transient control effort grows quickly with $\gamma$.
\end{itemize}

The paper is organized as follows. Section~\ref{sec:prob} states the problem, Section~\ref{sec:ctrl} presents the controller, Sections~\ref{sec:main} and \ref{sec:cor} contain the main theorem and its corollaries, Section~\ref{sec:sharp} discusses how tight the bounds are, and Section~\ref{sec:sim} reports simulations.

\textit{Notation.} $\|\cdot\|$ is the Euclidean norm; $p=d/dt$. A transfer function applied to a time signal denotes the output of the corresponding filter with zero initial conditions, and $\varepsilon(t)$ denotes a generic exponentially decaying term. Bounds on measurable signals hold for almost all $t$. Throughout, $m=\rho-1$; sums and products over an empty index set are zero and one, respectively.

\section{Problem Formulation}\label{sec:prob}

Consider the single-input/single-output plant
\begin{align}
\dot{x}_{p}(t)&=A_{p}x_{p}(t)+B_{p}\left(u(t)+\varphi(t)\right), \label{eq:plant}\\
y(t)&=C_{p}x_{p}(t), \label{eq:y}
\end{align}
with state $x_{p}\in\R^{n}$, input $u\in\R$, output $y\in\R$ and input disturbance $\varphi\in\R$. The matrices $A_{p}$, $B_{p}$, $C_{p}$ are constant and unknown. The transfer function from $u$ to $y$ is
\begin{align}
W(s)=k_{p}\frac{N_{p}(s)}{D_{p}(s)}, \label{eq:W}
\end{align}
with $N_{p}$ and $D_{p}$ monic of degrees $n-\rho$ and $n$, where $\rho\geq1$ is the relative degree. The reference model is
\begin{align}
y_{m}=M(s)\,r,\qquad M(s)=k_{m}\frac{N_{m}(s)}{D_{m}(s)}, \label{eq:M}
\end{align}
with $N_{m}$, $D_{m}$ monic and Hurwitz, and $r(t)$ piecewise continuous and uniformly bounded. The reference model may be started from nonzero initial conditions; (\ref{eq:M}) is then understood up to an exponentially decaying term, which enters the analysis only through the initial condition of the error state. The output error is
\begin{align}
e_{1}(t)=y(t)-y_{m}(t). \label{eq:e1}
\end{align}

The following assumptions are made, with $m=\rho-1$.
\begin{description}
\item[{\bf (A1)}] $(A_{p},B_{p},C_{p})$ is minimal; $n$ and $\rho$ are known.
\item[{\bf (A2)}] $N_{p}(s)$ is Hurwitz.
\item[{\bf (A3)}] The sign of $k_{p}$ is known; without loss of generality $k_{p}>0$ and $k_{m}>0$. If $\rho\geq2$, a constant $\bar{k}_{p}\geq k_{p}$ is known.
\item[{\bf (A4)}] The reference model is $M(s)=k_{m}/[(s+a_{m})L(s)]$, with $a_{m}>0$ and $L(s)=\prod_{i=1}^{m}(s+l_{i})$, $l_{i}>0$. For $\rho=1$, $L(s)=1$.
\item[{\bf (A5)}] $\varphi(t)$ is measurable and $|\varphi(t)|\leq m_{\varphi}$. If $\rho=1$, $\varphi$ is in addition locally absolutely continuous with $|\dot\varphi(t)|\leq m_{\dot\varphi}$.
\end{description}
Under (A4), $M$ has relative degree $\rho\leq n$, $N_{m}=1$, and $M(s)L(s)=k_{m}/(s+a_{m})$ is SPR. Write $L(s)=\sum_{j=0}^{m}\alpha_{j}s^{j}$, with $\alpha_{m}=1$ and $\alpha_{0}=\prod_{i}l_{i}$, and order the factors so that $l_{m}=\min_{i}l_{i}$.

With the input and output filters
\begin{align}
\dot{v}_{1}=\Lambda v_{1}+g\,u,\qquad \dot{v}_{2}=\Lambda v_{2}+g\,y, \label{eq:filters}
\end{align}
where $v_{1},v_{2}\in\R^{n-1}$, $(\Lambda,g)$ is controllable and $\Lambda$ is Hurwitz, define the regressor
\begin{align}
\omega=\begin{bmatrix} v_{1}^{T} & y & v_{2}^{T} & r\end{bmatrix}^{T}\in\R^{2n}. \label{eq:omega}
\end{align}
Under (A1)--(A2) and (A4) there is a constant vector $\theta^{\ast}=[\theta_{1}^{\ast T}\ \theta_{2}^{\ast}\ \theta_{3}^{\ast T}\ \theta_{4}^{\ast}]^{T}\in\R^{2n}$, with $\theta_{4}^{\ast}=k_{m}/k_{p}$, such that $u=\theta^{\ast T}\omega$ gives $y=M(s)r$ when $\varphi\equiv0$ \cite{IS:1996}. Let $\theta_{r}^{\ast}=[\theta_{1}^{\ast T}\ \theta_{2}^{\ast}\ \theta_{3}^{\ast T}]^{T}\in\R^{2n-1}$ and $k^{\ast}=1/\theta_{4}^{\ast}=k_{p}/k_{m}$.

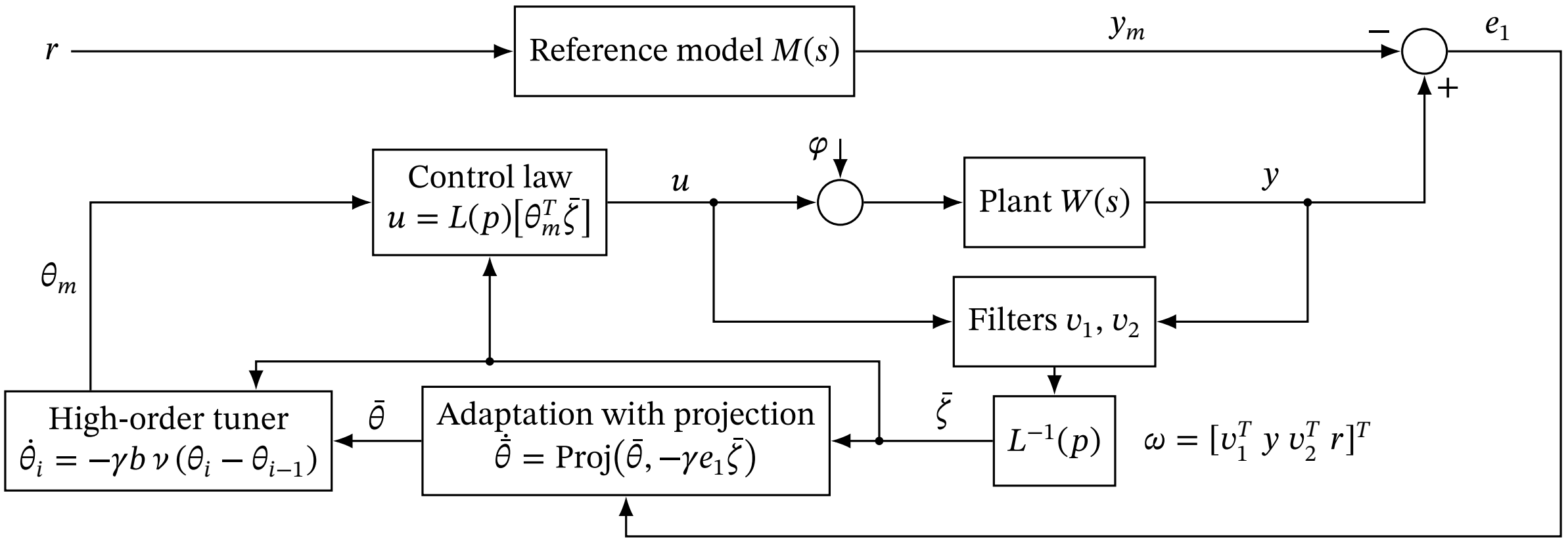
\begin{figure*}[t]
\centering
\begin{tikzpicture}[>={Latex[length=2mm]}, line width=0.6pt, font=\fontsize{9.5}{11.5}\selectfont, x=0.98cm, y=0.80cm,
  blk/.style={draw, rectangle, minimum height=9mm, inner sep=4pt, align=center},
  sum/.style={draw, circle, inner sep=0pt, minimum size=4.5mm}]
\node[blk] (model) at (6.6,4.9) {Reference model $M(s)$};
\node[blk] (ctrl)  at (4.6,3.0) {Control law\\ $u=L(p)\big[\theta_{m}^{T}\bze\big]$};
\node[sum] (su)    at (8.2,3.0) {};
\node[blk] (plant) at (10.4,3.0) {Plant $W(s)$};
\node[sum] (se)    at (14.2,4.9) {};
\node[blk] (filt)  at (10.4,1.5) {Filters $v_{1}$, $v_{2}$};
\node[blk] (lead)  at (10.4,0.0) {$L^{-1}(p)$};
\node[blk] (adap)  at (6.0,0.0) {Adaptation with projection\\ $\dot{\bth}=\mathrm{Proj}\big(\bth,-\gamma e_{1}\bze\big)$};
\node[blk] (tun)   at (1.3,0.0) {High-order tuner\\ $\dot{\theta}_{i}=-\gamma b\,\nu\,(\theta_{i}-\theta_{i-1})$};
\draw[->] (0.3,4.9) node[left] {$r$} -- (model);
\draw[->] (model) -- node[above, pos=0.5] {$y_{m}$} node[above, pos=0.96] {$-$} (se);
\draw[->] (se) -- (15.6,4.9) node[above, pos=0.45] {$e_{1}$} -- (15.6,-1.2) -- (6.0,-1.2) -- (adap);
\draw[->] (ctrl) -- node[above, pos=0.35] {$u$} (su);
\draw[->] (8.2,3.8) node[left, yshift=-1mm] {$\varphi$} -- (su);
\draw[->] (su) -- (plant);
\draw[->] (plant) -- (14.2,3.0) node[above, pos=0.45] {$y$} -- node[right, pos=0.9] {$+$} (se);
\fill (6.9,3.0) circle (1.2pt);
\draw[->] (6.9,3.0) |- (filt.west);
\fill (13.0,3.0) circle (1.2pt);
\draw[->] (13.0,3.0) |- (filt.east);
\draw[->] (filt) -- (lead);
\node[anchor=west] at (11.2,0.0) {$\omega=[v_{1}^{T}\ y\ v_{2}^{T}\ r]^{T}$};
\draw[->] (lead) -- node[above, pos=0.3] {$\bze$} (adap);
\fill (8.6,0.0) circle (1.2pt);
\draw[->] (8.6,0.0) -- (8.6,1.0) -- (4.6,1.0) -- (ctrl);
\fill (4.6,1.0) circle (1.2pt);
\draw[->] (4.6,1.0) -- (2.2,1.0) -- (2.2,0.0 |- tun.north);
\draw[->] (adap) -- node[above] {$\bth$} (tun);
\draw[->] (0.5,0.0 |- tun.north) -- (0.5,3.0) node[left, pos=0.6] {$\theta_{m}$} -- (ctrl);
\end{tikzpicture}
\caption{Closed-loop system. The filters are driven by $u$ and $y$, and the regressor $\omega$ also contains $y$ and $r$ (connection of $r$ not drawn); $\bze=[\zeta^{T}\ 1/\alpha_{0}]^{T}$ with $L(p)\zeta=\omega$, and $\nu=1+\|\bze\|^{2}$. The tuner is a chain of $m=\rho-1$ stages driven by $\theta_{0}=\bth$. For $\rho=1$ there is no tuner and $L=1$, so that $u=\bth^{T}\bom$.}
\label{fig:block}
\end{figure*}

\subsection{Error equation with an equivalent disturbance}

Let $X=[x_{p}^{T}\ v_{1}^{T}\ v_{2}^{T}]^{T}\in\R^{3n-2}$. The disturbance acts on the plant but not on the filter $v_{1}$, so
\begin{align}
\dot{X}=A_{0}X+B_{0}u+B_{\varphi}\varphi,\qquad y=h_{c}^{T}X, \label{eq:X}
\end{align}
with
\begin{align*}
A_{0}&=\begin{bmatrix}A_{p} & 0 & 0\\ 0 & \Lambda & 0\\ gC_{p} & 0 & \Lambda\end{bmatrix},\quad
B_{0}=\begin{bmatrix}B_{p}\\ g\\ 0\end{bmatrix},\\
B_{\varphi}&=\begin{bmatrix}B_{p}\\ 0\\ 0\end{bmatrix},\quad
h_{c}=\begin{bmatrix}C_{p}^{T}\\ 0\\ 0\end{bmatrix}.
\end{align*}
Since $[v_{1}^{T}\ y\ v_{2}^{T}]^{T}=\Omega X$ with
\begin{align*}
\Omega=\begin{bmatrix}0 & I & 0\\ C_{p} & 0 & 0\\ 0 & 0 & I\end{bmatrix},
\end{align*}
adding and subtracting $B_{0}\theta^{\ast T}\omega$ in (\ref{eq:X}) yields
\begin{align}
\dot{X}=A_{c}X+b_{c}r+k^{\ast}b_{c}\left(u-\theta^{\ast T}\omega\right)+B_{\varphi}\varphi, \label{eq:Xc}
\end{align}
where $A_{c}=A_{0}+B_{0}\theta_{r}^{\ast T}\Omega$ is Hurwitz, $b_{c}=\theta_{4}^{\ast}B_{0}$, and $(A_{c},b_{c},h_{c})$ is a nonminimal realization of $M(s)$. By the matching equation, $\det(sI-A_{c})=N_{p}(s)D_{m}(s)[\det(sI-\Lambda)]^{2}$, whose factors are Hurwitz by (A2), (A4) and the choice of $\Lambda$. The reference model is represented by $\dot{X}_{m}=A_{c}X_{m}+b_{c}r$, $y_{m}=h_{c}^{T}X_{m}$; this realization is used only in the analysis, the model being implemented from the known $M(s)$. Since $M$ has relative degree $\rho$,
\begin{align}
h_{c}^{T}A_{c}^{i}b_{c}=0\ \ (0\leq i\leq\rho-2),\qquad h_{c}^{T}A_{c}^{\rho-1}b_{c}=k_{m}. \label{eq:markov}
\end{align}

The term $B_{\varphi}\varphi$ is not in the range of $b_{c}$. The next lemma replaces it by a matched equivalent disturbance.

\begin{lemma}\label{lem:error}
Let $\chi\in\R^{n-1}$ be the solution of $\dot\chi=\Lambda\chi+g\varphi$, $\chi(0)=0$, let $E=[0\ \ I\ \ 0]^{T}\in\R^{(3n-2)\times(n-1)}$, and define
\begin{align}
d(t)=\varphi(t)-\theta_{1}^{\ast T}\chi(t),\qquad x_{e}=X-X_{m}+E\chi. \label{eq:d}
\end{align}
Then
\begin{align}
\dot{x}_{e}=A_{c}x_{e}+k^{\ast}b_{c}\left(u-\theta^{\ast T}\omega+d\right),\qquad e_{1}=h_{c}^{T}x_{e}. \label{eq:xe}
\end{align}
Moreover, $d$ is bounded and, if $\varphi$ is absolutely continuous with $|\dot\varphi|\leq m_{\dot\varphi}$, so is $\dot d$. Throughout, $\bar d$ and $\dbar$ denote any constants such that $|d(t)|\leq\bar{d}$ and $|\dot d(t)|\leq\dbar$ for almost all $t\geq0$; a sufficient choice is
\begin{align}
\bar{d}=(1+c_{0})\,m_{\varphi},\qquad \dbar=m_{\dot\varphi}+c_{1}m_{\varphi}, \label{eq:dbounds}
\end{align}
$c_{0}=\|\theta_{1}^{\ast}\|\|g\|\kappa_{\Lambda}/\lambda_{\Lambda}$, $c_{1}=\|\theta_{1}^{\ast}\|\|g\|(1+\|\Lambda\|\kappa_{\Lambda}/\lambda_{\Lambda})$, where $\|e^{\Lambda t}\|\leq\kappa_{\Lambda}e^{-\lambda_{\Lambda}t}$. Tighter bounds may be used when available, for instance $\bar d=(1+\|w_{f}\|_{\mathcal{L}_{1}})m_{\varphi}$, where $w_{f}$ is the impulse response of $W_{f}(s)=\theta_{1}^{\ast T}(sI-\Lambda)^{-1}g$. If $\varphi$ is locally absolutely continuous and $\dot\varphi\in\mathcal{L}_{1}$, then $\dot d\in\mathcal{L}_{1}$.
\end{lemma}

\begin{proof}
From (\ref{eq:Xc}), $\frac{d}{dt}(X-X_{m})=A_{c}(X-X_{m})+k^{\ast}b_{c}(u-\theta^{\ast T}\omega)+B_{\varphi}\varphi$. Since $A_{0}E=E\Lambda$ and $\Omega E\chi=[\chi^{T}\ 0\ 0]^{T}$, one has $A_{c}E\chi=E\Lambda\chi+B_{0}\theta_{1}^{\ast T}\chi$. Using $B_{\varphi}+Eg=B_{0}=k^{\ast}b_{c}$,
\begin{align*}
\dot{x}_{e}&=A_{c}(X-X_{m})+k^{\ast}b_{c}(u-\theta^{\ast T}\omega)\\
&\quad+B_{\varphi}\varphi+E\Lambda\chi+Eg\varphi\\
&=A_{c}x_{e}+k^{\ast}b_{c}\left(u-\theta^{\ast T}\omega+\varphi-\theta_{1}^{\ast T}\chi\right).
\end{align*}
The output is unchanged because $h_{c}^{T}E=0$. The bounds (\ref{eq:dbounds}) follow from $\|\chi(t)\|\leq(\|g\|\kappa_{\Lambda}/\lambda_{\Lambda})m_{\varphi}$ and $\dot d=\dot\varphi-\theta_{1}^{\ast T}(\Lambda\chi+g\varphi)$. Finally, $\dot\chi$ satisfies $\frac{d}{dt}\dot\chi=\Lambda\dot\chi+g\dot\varphi$, so $\dot\chi\in\mathcal{L}_{1}$ whenever $\dot\varphi\in\mathcal{L}_{1}$.
\end{proof}

In input--output terms, $d=(1-W_{f}(s))\varphi$ with $W_{f}(s)=\theta_{1}^{\ast T}(sI-\Lambda)^{-1}g$, and $e_{1}=k^{\ast}M(s)[u-\theta^{\ast T}\omega+d]$ up to exponentially decaying terms. The state $\chi$ is used only in the analysis. If $\varphi$ is not absolutely continuous with bounded derivative, set $\dbar=\infty$.

\begin{description}
\item[{\bf (A6)}] A constant $\Mth\geq\sqrt{\|\theta^{\ast}\|^{2}+\bar d^{\,2}}$ is known.
\end{description}

\subsection{Projection}

Let $\mathcal{B}=\{\vartheta:\|\vartheta\|\leq\Mth\}$, and let $T_{\mathcal{B}}(\bth)$ and $N_{\mathcal{B}}(\bth)$ be its tangent and normal cones at $\bth\in\mathcal{B}$. For a vector $\tau$ define $\mathrm{Proj}(\bth,\tau)$ as the Euclidean projection of $\tau$ onto $T_{\mathcal{B}}(\bth)$, that is,
\begin{align}
\mathrm{Proj}(\bth,\tau)=\begin{cases}\tau-\dfrac{\bth^{T}\tau}{\|\bth\|^{2}}\bth, & \text{if }\|\bth\|=\Mth\text{ and }\bth^{T}\tau>0,\\[2mm] \tau, & \text{otherwise.}\end{cases} \label{eq:proj}
\end{align}
With $\tau=-\gamma\epsilon\xi$ this is the law $\dot{\bth}=-\sigma\bth-\gamma\epsilon\xi$ of \cite{HC:1994}, in which $\sigma$ is a projection factor, not a leakage term: it removes the outward radial component of the update on the boundary of the ball and is zero elsewhere. The adaptation laws below have the form $\dot{\bth}=\mathrm{Proj}(\bth,\tau)$, equivalently $\dot{\bth}\in\tau-N_{\mathcal{B}}(\bth)$, with $\bth(0)\in\mathcal{B}$. The closed loop is then a projected dynamical system on the closed convex set $\R^{N}\times\mathcal{B}$ \cite{DN:1993}; a solution is an absolutely continuous function that remains in this set and satisfies the equations for almost all $t$. Before projection the right-hand side is measurable and locally bounded in $t$ and locally Lipschitz in the state, so local existence and uniqueness follow from \cite{ET:2005}; the bounds of Theorem~\ref{thm:gen} exclude finite escape. Since $\tau-\mathrm{Proj}(\bth,\tau)\in N_{\mathcal{B}}(\bth)$ and projection onto a closed convex cone does not increase the norm:
\begin{description}
\item[{\bf (P1)}] $\|\bth(t)\|\leq\Mth$ for all $t$;
\item[{\bf (P2)}] $(\bth-\vartheta)^{T}\left(\mathrm{Proj}(\bth,\tau)-\tau\right)\leq0$ for every $\vartheta\in\mathcal{B}$;
\item[{\bf (P3)}] $\|\mathrm{Proj}(\bth,\tau)\|\leq\|\tau\|$.
\end{description}

\section{Controller}\label{sec:ctrl}

The controller described in this section is summarized in the block diagram of Figure~\ref{fig:block}.

Let $\zeta\in\R^{2n}$ be the filtered regressor defined by
\begin{align}
L(p)\,\zeta=\omega,\qquad \zeta(0)=\dot\zeta(0)=\cdots=\zeta^{(m-1)}(0)=0, \label{eq:zeta}
\end{align}
realized with the states $\zeta,\dot\zeta,\ldots,\zeta^{(m-1)}$, so that $\zeta^{(m)}=\omega-\sum_{j<m}\alpha_{j}\zeta^{(j)}$ is also available. Define
\begin{align}
\bom=\begin{bmatrix}\omega\\ 1\end{bmatrix},\qquad \bze=\begin{bmatrix}\zeta\\ 1/\alpha_{0}\end{bmatrix},\qquad \nu=1+\|\bze\|^{2}, \label{eq:aug}
\end{align}
so that $L(p)\bze=\bom$. The controller has three parts. The first is the B-MRAC adaptation law with the filtered regressor,
\begin{align}
\dot{\bth}=\mathrm{Proj}\left(\bth,-\gamma\,e_{1}\bze\right),\qquad \|\bth(0)\|\leq\Mth. \label{eq:law}
\end{align}
The second is a high-order tuner: with $\theta_{0}:=\bth$,
\begin{align}
\dot\theta_{i}=-\gamma\,b\,\nu\left(\theta_{i}-\theta_{i-1}\right),\quad \theta_{i}(0)=\bth(0),\quad i=1,\ldots,m, \label{eq:tuner}
\end{align}
where $b>0$ is a design constant. The third is the control law
\begin{align}
u=L(p)\left[\theta_{m}^{T}\bze\right]=\sum_{j=0}^{m}\alpha_{j}\frac{d^{j}}{dt^{j}}\left(\theta_{m}^{T}\bze\right). \label{eq:u}
\end{align}

\begin{lemma}[Implementability]\label{lem:impl}
For $1\leq j\leq i\leq m$, the derivative $\theta_{i}^{(j)}$ is a polynomial function of $\gamma b$, $\theta_{i-j},\ldots,\theta_{i}$ and $\bze,\ldots,\bze^{(j-1)}$. Consequently, (\ref{eq:u}) is a continuous function of the controller states and of $\omega$, hence continuous in time wherever $r$ is; it involves no derivative of $y$ or of $e_{1}$.
\end{lemma}

\begin{proof}
By induction on $j$. For $j=1$ this is (\ref{eq:tuner}). Differentiating $\theta_{i}^{(j)}$ produces $\nu^{(j)}$, which depends on $\bze,\ldots,\bze^{(j)}$, and the derivatives $\theta_{i}^{(j)},\theta_{i-1}^{(j)}$ of lower stages, to which the induction hypothesis applies as long as $j\leq i-1$. Hence $\theta_{m}^{(j)}$, $j\leq m$, depends on $\theta_{0}=\bth$ but not on $\dot{\bth}$. The Leibniz rule in (\ref{eq:u}) involves $\theta_{m}^{(i)}$ and $\bze^{(j-i)}$ with $i\leq j\leq m$, all available.
\end{proof}

For $\rho=1$ ($m=0$) one has $L=1$, $\zeta=\omega$, $\bze=\bom$, no tuner, and $u=\bth^{T}\bom$ with $\dot{\bth}=\mathrm{Proj}(\bth,-\gamma e_{1}\bom)$: this is the B-MRAC of \cite{HC:1990,HC:1994} with the additional parameter that multiplies the constant regressor, which estimates the disturbance. For $m=1$, $u=\dot\theta_{1}^{T}\bze+\theta_{1}^{T}\bom$. For $m=2$, with $v=\theta_{2}^{T}\bze$,
\begin{align*}
\dot v&=\dot\theta_{2}^{T}\bze+\theta_{2}^{T}\dot{\bze},\\
\ddot v&=\ddot\theta_{2}^{T}\bze+2\dot\theta_{2}^{T}\dot{\bze}+\theta_{2}^{T}\ddot{\bze},\\
\ddot\theta_{2}&=-\gamma b\,\dot\nu\,(\theta_{2}-\theta_{1})-\gamma b\,\nu\,(\dot\theta_{2}-\dot\theta_{1}),\\
\dot\nu&=2\bze^{T}\dot{\bze},
\end{align*}
and $u=\ddot v+\alpha_{1}\dot v+\alpha_{0}v$. The tuner bandwidth $\gamma b\nu$ is proportional to the adaptation gain.

\begin{remark}[Relation with sliding mode control]\label{rem:smc}
For $\rho=1$, dividing the adaptation law by $\gamma$ and letting $\gamma\to\infty$ formally gives $\bth=-\Mth\,\bom\,\sgn(e_{1})/\|\bom\|$, that is, $u=-\Mth\|\bom\|\sgn(e_{1})$, a relay law with modulation $\Mth\|\bom\|$ \cite{YNCH:2012}. This limit is heuristic; the results below hold for finite $\gamma$ and do not rely on it.
\end{remark}

\section{Main Result}\label{sec:main}

\subsection{Error equation}

Let $d$ and $x_{e}$ be as in Lemma~\ref{lem:error}. Define the filtered disturbance $d_{f}=\xi_{m}$ through the cascade, with $\xi_{0}=d$,
\begin{align}
\dot\xi_{i}=-l_{i}\xi_{i}+l_{i}\xi_{i-1},\quad \xi_{i}(0)=\xi^{0},\quad i=1,\ldots,m, \label{eq:df}
\end{align}
where $\xi^{0}=d(0)$ if $\varphi$ is locally absolutely continuous and $\xi^{0}=0$ otherwise. Thus $d_{f}=\frac{\alpha_{0}}{L(s)}d$ up to initial conditions; for $m=0$, $d_{f}=d$. Let
\begin{align}
\begin{split}
\bth^{\ast}(t)&=\begin{bmatrix}\theta^{\ast}\\ -d_{f}(t)\end{bmatrix},\qquad \tth=\bth-\bth^{\ast}(t),\qquad \eta_{i}=\theta_{i}-\theta_{i-1},\\
w&=\left(\theta_{m}-\bth^{\ast}\right)^{T}\bze=\tth^{T}\bze+\sum_{i=1}^{m}\eta_{i}^{T}\bze .
\end{split} \label{eq:defs}
\end{align}
Let $R_{j}(A)=\sum_{i=j+1}^{m}\alpha_{i}A^{i-j-1}$, $j=0,\ldots,m-1$, which are the coefficients of the identity $L(s)I-L(A)=(sI-A)\sum_{j=0}^{m-1}s^{j}R_{j}(A)$.

\begin{lemma}\label{lem:errg}
Let
\begin{align}
\xb=x_{e}-k^{\ast}\sum_{j=0}^{m-1}R_{j}(A_{c})\,b_{c}\,w^{(j)},\qquad b_{L}=L(A_{c})\,b_{c}. \label{eq:xb}
\end{align}
Then
\begin{align}
\dot{\xb}=A_{c}\xb+k^{\ast}b_{L}\,w,\qquad e_{1}=h_{c}^{T}\xb, \label{eq:err}
\end{align}
$(A_{c},b_{L},h_{c})$ is a realization of $M(s)L(s)$, and $h_{c}^{T}b_{L}=k_{m}$. Moreover $|d_{f}(t)|\leq\bar d$ and
\begin{align}
|\dot{d}_{f}(t)|\leq\dfb:=\min\left\{2\,l_{m}\bar d,\ \dbar\right\}, \label{eq:dfb}
\end{align}
for $m\geq1$, and with $\dfb:=\dbar$ for $m=0$. If $\varphi$ is locally absolutely continuous and $\dot\varphi\in\mathcal{L}_{1}$, then $\dot{d}_{f}\in\mathcal{L}_{1}$. Finally, $\xb(0)$ does not depend on $\gamma$ or $b$.
\end{lemma}

\begin{proof}
By (\ref{eq:zeta}), $\theta^{\ast T}\omega=L(p)[\theta^{\ast T}\zeta]$, and by (\ref{eq:df}), $\prod_{i}(p+l_{i})[\xi_{m}]=\alpha_{0}d$, that is, $d=L(p)[d_{f}/\alpha_{0}]$ almost everywhere. With (\ref{eq:u}),
\begin{align*}
u-\theta^{\ast T}\omega+d=L(p)\left[\theta_{m}^{T}\bze-\theta^{\ast T}\zeta+\frac{d_{f}}{\alpha_{0}}\right]=L(p)[w].
\end{align*}
For $m=0$ this is (\ref{eq:xe}) with $w=\tth^{T}\bom$, and there is nothing else to prove. For $m\geq1$ the signals $\theta_{m}$, $\zeta$ and $d_{f}$ have $m-1$ continuous derivatives and an absolutely continuous derivative of order $m-1$, so $w^{(j)}$, $j\leq m$, is well defined. From (\ref{eq:xe}), writing $A=A_{c}$, $b=b_{c}$,
\begin{align*}
\dot{\xb}&=Ax_{e}+k^{\ast}b\,L(p)[w]-k^{\ast}\sum_{j}R_{j}(A)b\,w^{(j+1)}\\
&=A\xb+k^{\ast}\Big(L(p)I-(pI-A)\sum_{j}p^{j}R_{j}(A)\Big)b\,[w]\\
&=A\xb+k^{\ast}L(A)b\,w.
\end{align*}
Each $R_{j}(A)$ has degree at most $m-1=\rho-2$ in $A$, so $h_{c}^{T}R_{j}(A)b=0$ by (\ref{eq:markov}); hence $e_{1}=h_{c}^{T}x_{e}=h_{c}^{T}\xb$, and likewise $h_{c}^{T}(sI-A)^{-1}L(A)b=L(s)M(s)$ and $h_{c}^{T}L(A)b=h_{c}^{T}A^{\rho-1}b=k_{m}$.

For $m=0$ the bounds are those of Lemma~\ref{lem:error}. For $m\geq1$, each stage of (\ref{eq:df}) is a convex average of $\xi^{0}$ and past values of its input, and $|\xi^{0}|\leq\bar d$ in both cases, which gives $|\xi_{i}|\leq\bar d$ and $|\dot{d}_{f}|=l_{m}|\xi_{m-1}-\xi_{m}|\leq2l_{m}\bar d$. If $\varphi$ is locally absolutely continuous, so is $d$, and $\dot\xi_{i}$ satisfies $\frac{d}{dt}\dot\xi_{i}=-l_{i}\dot\xi_{i}+l_{i}\dot\xi_{i-1}$ with $\dot\xi_{i}(0)=0$, so the bound $\dbar$ and integrability of $\dot d$ propagate through the cascade; $\dot d\in\mathcal{L}_{1}$ if $\dot\varphi\in\mathcal{L}_{1}$ (Lemma~\ref{lem:error}).

Initial value: $\theta_{i}(0)=\bth(0)$ gives $\theta_{m}^{(j)}(0)=0$ for $1\leq j\leq m$ by Lemma~\ref{lem:impl}; $\bze^{(j)}(0)=0$ and $d_{f}^{(j)}(0)=0$ for $1\leq j\leq m-1$ by (\ref{eq:zeta}) and (\ref{eq:df}). Hence $w^{(j)}(0)=0$ for $1\leq j\leq m-1$ and $w(0)=(\bth(0)-\bth^{\ast}(0))^{T}\bze(0)$, so that $\xb(0)=x_{e}(0)-k^{\ast}R_{0}(A_{c})b_{c}w(0)$ for $m\geq1$ and $\xb(0)=x_{e}(0)$ for $m=0$.
\end{proof}

Equation (\ref{eq:err}) is exact. For $\rho\geq2$ the lead $L(s)$ is paid for with a lag $\alpha_{0}/L(s)$ on the disturbance, which is why no bound on $\dot\varphi$ is needed in that case. The next lemma exploits the choice of reference model in (A4): although $(A_{c},b_{L},h_{c})$ is not minimal, the output error obeys a first-order equation with the known decay coefficient $a_{m}$ and with input gain $k_{p}$, which is positive and, when required, has a known upper bound.

\begin{lemma}\label{lem:scalar}
Let $g_{c}=(A_{c}^{T}+a_{m}I)h_{c}$ and $\epsilon(t)=g_{c}^{T}e^{A_{c}t}\xb(0)$. Then
\begin{align}
\dot e_{1}=-a_{m}e_{1}+k_{p}\,w+\epsilon(t), \label{eq:scalarerr}
\end{align}
and there are constants $\kappa_{c},\lambda_{c}>0$, depending on the plant but not on $\gamma$ or $b$, such that $|\epsilon(t)|\leq\kappa_{c}e^{-\lambda_{c}t}\|\xb(0)\|$. If $n=1$, then $\epsilon\equiv0$.
\end{lemma}

\begin{proof}
From (\ref{eq:err}), $\dot e_{1}=h_{c}^{T}A_{c}\xb+k^{\ast}h_{c}^{T}b_{L}w=-a_{m}e_{1}+k_{p}w+g_{c}^{T}\xb$. The transfer function from $w$ to $g_{c}^{T}\xb$ is $k^{\ast}[h_{c}^{T}A_{c}(sI-A_{c})^{-1}b_{L}+a_{m}h_{c}^{T}(sI-A_{c})^{-1}b_{L}]=k^{\ast}[(s+a_{m})M(s)L(s)-h_{c}^{T}b_{L}]=0$, because $M(s)L(s)=k_{m}/(s+a_{m})$ and $h_{c}^{T}b_{L}=k_{m}$. Hence $g_{c}^{T}A_{c}^{i}b_{L}=0$ for all $i\geq0$, so $g_{c}^{T}e^{A_{c}t}b_{L}\equiv0$ and $g_{c}^{T}\xb(t)=g_{c}^{T}e^{A_{c}t}\xb(0)$. The bound holds because $A_{c}$ is Hurwitz. For $n=1$, $A_{c}=-a_{m}$ and $g_{c}=0$.
\end{proof}

The term $\epsilon$ collects the modes of the nonminimal realization that are not excited by $w$; it depends on the initial conditions of the plant and of the filters, and it affects only the transient. A first-order error equation is also what makes the performance bounds of \cite{DI:1995} directly computable; there it results from dynamic certainty equivalence, whereas here it follows from the choice of the reference model in (A4).

\subsection{Main result}

Define
\begin{align}
\begin{split}
\kappa_{m}&=2^{m}+2,\qquad b^{\ast}=\frac{8\kappa_{m}\bar{k}_{p}}{a_{m}},\\
\lambda_{1}&=\begin{cases}a_{m}, & \rho=1,\\ \min\{a_{m},\gamma b/4\}, & \rho\geq2,\end{cases}
\end{split} \label{eq:bstar}
\end{align}
and
\begin{align}
\begin{split}
V_{0}&=e_{1}^{2}(0)+\frac{k_{p}}{\gamma}\|\bth(0)-\bth^{\ast}(0)\|^{2},\\
\varepsilon_{0}(t)&=\frac{2}{a_{m}}\int_{0}^{t}e^{-\lambda_{1}(t-s)}\epsilon^{2}(s)\,ds .
\end{split} \label{eq:V0}
\end{align}
By Lemma~\ref{lem:scalar}, $\varepsilon_{0}(t)$ decays exponentially, vanishes identically if $\xb(0)=0$ or $n=1$, and does not depend on $\gamma$ when $\lambda_{1}=a_{m}$.

\begin{lemma}\label{lem:bounded}
Let (A1)--(A2) hold and $0\leq j\leq\max\{m-1,0\}$. There are constants $c_{y}$, $c_{\varphi}$, $c_{r}$ and $c_{\varepsilon}$, the last one depending on the initial conditions, such that along any solution defined on $[0,T)$
\begin{align*}
\sup_{[0,T)}\|\zeta^{(j)}\|&\leq c_{y}\sup_{[0,T)}\left(|y|+|y^{(j)}|\right)\\
&\quad+c_{\varphi}m_{\varphi}+c_{r}\sup|r|+c_{\varepsilon}.
\end{align*}
\end{lemma}

\begin{proof}
The blocks of $\zeta^{(j)}$ associated with $y$, $v_{2}$ and $r$ are outputs of stable proper filters driven by $y$ or $r$. The remaining block is $\zeta_{1}=F(s)[u]+\varepsilon$ with $F(s)=L^{-1}(s)(sI-\Lambda)^{-1}g$, stable with relative degree $\rho$. Since the plant is minimal and $N_{p}$ is Hurwitz, $F(s)[u+\varphi]=F(s)W^{-1}(s)[y]+\varepsilon$, where $F W^{-1}$ is proper, because $F$ and $W$ have the same relative degree, and stable \cite{IS:1996}. Hence $\zeta_{1}^{(j)}=FW^{-1}[y^{(j)}]-s^{j}F[\varphi]+\varepsilon$, and $s^{j}F$ is strictly proper for $j\leq m$.
\end{proof}

\begin{theorem}\label{thm:gen}
Consider the plant (\ref{eq:plant}), the reference model, the filters, (\ref{eq:zeta}), the adaptation law (\ref{eq:law}), the tuner (\ref{eq:tuner}) and the control law (\ref{eq:u}), under (A1)--(A6), with $b\geq b^{\ast}$ if $\rho\geq2$. Then all closed-loop signals are bounded and:
\begin{enumerate}
\item[(i)] for all $t\geq0$,
\begin{align}
e_{1}^{2}(t)&\leq e^{-\lambda_{1}t}V_{0}+\varepsilon_{0}(t)+\frac{4k_{p}\Mth^{2}}{\gamma}\left(1-e^{-\lambda_{1}t}\right)\nonumber\\
&\quad+\frac{4k_{p}\Mth}{\gamma}\int_{0}^{t}e^{-\lambda_{1}(t-s)}|\dot{d}_{f}(s)|\,ds \label{eq:ultint}\\
&\leq e^{-\lambda_{1}t}V_{0}+\varepsilon_{0}(t)+\frac{4k_{p}\Mth}{\gamma}\left(\Mth+\frac{\dfb}{\lambda_{1}}\right); \label{eq:ult}
\end{align}
\item[(ii)] for all $T>0$, with $c_{\epsilon}=(2/a_{m})\int_{0}^{\infty}\epsilon^{2}(s)\,ds$,
\begin{align}
\frac{1}{T}\int_{0}^{T}e_{1}^{2}(t)\,dt&\leq\frac{V_{0}+c_{\epsilon}}{a_{m}T}+\frac{4k_{p}\Mth}{a_{m}\gamma}\,\frac{1}{T}\int_{0}^{T}|\dot{d}_{f}(t)|\,dt\nonumber\\
&\leq\frac{V_{0}+c_{\epsilon}}{a_{m}T}+\frac{4k_{p}\Mth\dfb}{a_{m}\gamma}; \label{eq:ms}
\end{align}
\item[(iii)] if $\varphi$ is locally absolutely continuous and $\dot\varphi\in\mathcal{L}_{1}$ (in particular if $\varphi$ is constant), then $e_{1}(t)\to0$ for every $\gamma>0$. For $\rho\geq2$ the same holds whenever $\dot{d}_{f}\in\mathcal{L}_{1}$, for instance when $\varphi$ is piecewise constant with finitely many jumps.
\end{enumerate}
Moreover, $\lambda_{1}=a_{m}$ whenever $\rho=1$ or $\gamma\geq4a_{m}/b$.
\end{theorem}

\begin{proof}
Let $c_{i}=2^{1-i}$, $S=\sum_{i=1}^{m}c_{i}\|\eta_{i}\|^{2}$, $\tau=-\gamma e_{1}\bze$ and
\begin{align*}
V=e_{1}^{2}+\frac{k_{p}}{\gamma}\left(\|\tth\|^{2}+S\right).
\end{align*}
Note that $\eta_{i}(0)=0$, so $V(0)=V_{0}$; for $m=0$, $S\equiv0$ and Steps~2 and 3 below are void. From (\ref{eq:tuner}),
\begin{align*}
\dot\eta_{1}&=-\gamma b\nu\,\eta_{1}-\mathrm{Proj}(\bth,\tau),\\
\dot\eta_{i}&=-\gamma b\nu\,\eta_{i}+\gamma b\nu\,\eta_{i-1},\qquad i\geq2.
\end{align*}
\emph{Step 1.} By (\ref{eq:scalarerr}) and (\ref{eq:defs}), $\frac{d}{dt}e_{1}^{2}=-2a_{m}e_{1}^{2}+2k_{p}e_{1}\tth^{T}\bze+2k_{p}e_{1}\sum_{i}\eta_{i}^{T}\bze+2e_{1}\epsilon$, and $2k_{p}e_{1}\tth^{T}\bze=-(2k_{p}/\gamma)\tth^{T}\tau$. Therefore, with $V_{1}=e_{1}^{2}+(k_{p}/\gamma)\|\tth\|^{2}$,
\begin{align*}
\dot V_{1}&=-2a_{m}e_{1}^{2}+\frac{2k_{p}}{\gamma}\tth^{T}\left(\mathrm{Proj}(\bth,\tau)-\tau\right)-\frac{2k_{p}}{\gamma}\tth^{T}\dot{\bth}^{\ast}\\
&\quad+2k_{p}e_{1}\sum_{i=1}^{m}\eta_{i}^{T}\bze+2e_{1}\epsilon\\
&\leq-\frac{3a_{m}}{2}e_{1}^{2}+\frac{2}{a_{m}}\epsilon^{2}+\frac{4k_{p}\Mth}{\gamma}|\dot{d}_{f}|\\
&\quad+2k_{p}|e_{1}|\|\bze\|\sum_{i=1}^{m}\|\eta_{i}\|,
\end{align*}
using (P2) with $\vartheta=\bth^{\ast}(t)$, which belongs to $\mathcal{B}$ by (A6) and Lemma~\ref{lem:errg}, $\dot{\bth}^{\ast}=[0\ \cdots\ 0\ -\dot{d}_{f}]^{T}$, $\|\tth\|\leq2\Mth$, and $2e_{1}\epsilon\leq(a_{m}/2)e_{1}^{2}+(2/a_{m})\epsilon^{2}$.

\emph{Step 2.} By (P3), $\|\mathrm{Proj}(\bth,\tau)\|\leq\gamma|e_{1}|\|\bze\|$, so
\begin{align*}
\frac{k_{p}}{\gamma}\frac{d}{dt}\left(c_{1}\|\eta_{1}\|^{2}\right)\leq-2k_{p}b\nu\,c_{1}\|\eta_{1}\|^{2}+2k_{p}c_{1}|e_{1}|\|\bze\|\|\eta_{1}\|,
\end{align*}
and for $i\geq2$, by $2\eta_{i}^{T}\eta_{i-1}\leq\|\eta_{i}\|^{2}+\|\eta_{i-1}\|^{2}$,
\begin{align*}
\frac{k_{p}}{\gamma}\frac{d}{dt}\left(c_{i}\|\eta_{i}\|^{2}\right)\leq-k_{p}b\nu\,c_{i}\|\eta_{i}\|^{2}+k_{p}b\nu\,c_{i}\|\eta_{i-1}\|^{2}.
\end{align*}
Since $c_{i+1}=c_{i}/2$, summing over $i$ gives a coefficient of $k_{p}b\nu\|\eta_{i}\|^{2}$ not larger than $-c_{i}/2$ for every $i$:
\begin{align*}
\frac{k_{p}}{\gamma}\dot S\leq-\frac{k_{p}b}{2}\nu S+2k_{p}|e_{1}|\|\bze\|\|\eta_{1}\|.
\end{align*}

\emph{Step 3.} The cross terms containing $e_{1}$ and $\eta_{i}$ add up to $2k_{p}|e_{1}|\|\bze\|(2\|\eta_{1}\|+\sum_{i\geq2}\|\eta_{i}\|)$. By the Cauchy--Schwarz inequality, $(2\|\eta_{1}\|+\sum_{i\geq2}\|\eta_{i}\|)^{2}\leq(4/c_{1}+\sum_{i\geq2}1/c_{i})S=\kappa_{m}S$, and by Young's inequality
\begin{align*}
2k_{p}|e_{1}|\|\bze\|\sqrt{\kappa_{m}S}\leq\frac{a_{m}}{2}e_{1}^{2}+\frac{2k_{p}^{2}\kappa_{m}}{a_{m}}\|\bze\|^{2}S.
\end{align*}
Since $\|\bze\|^{2}\leq\nu$ and $b\geq b^{\ast}\geq8\kappa_{m}k_{p}/a_{m}$, the last term is at most $(k_{p}b/4)\nu S$, and
\begin{align}
\dot V\leq-a_{m}e_{1}^{2}-\frac{k_{p}b}{4}\nu S+\frac{4k_{p}\Mth}{\gamma}|\dot{d}_{f}|+\frac{2}{a_{m}}\epsilon^{2}. \label{eq:Vdot}
\end{align}
For $m=0$, Step~1 alone gives (\ref{eq:Vdot}) without the term in $S$.

\emph{Step 4.} Since $\nu\geq1$ and $e_{1}^{2}+(k_{p}/\gamma)S=V-(k_{p}/\gamma)\|\tth\|^{2}\geq V-4k_{p}\Mth^{2}/\gamma$, (\ref{eq:Vdot}) gives
\begin{align*}
\dot V\leq-\lambda_{1}V+\frac{4k_{p}\Mth^{2}\lambda_{1}}{\gamma}+\frac{4k_{p}\Mth}{\gamma}|\dot{d}_{f}|+\frac{2}{a_{m}}\epsilon^{2},
\end{align*}
and the comparison lemma yields (\ref{eq:ultint}) for $V$, hence for $e_{1}^{2}\leq V$; (\ref{eq:ult}) follows from (\ref{eq:dfb}). For (ii), integrate (\ref{eq:Vdot}) over $[0,T]$ and use $V(T)\geq0$.

\emph{Boundedness.} On the maximal interval of existence, $e_{1}$, $\tth$ and $\eta_{i}$ are bounded by constants independent of that interval, and so is $y=e_{1}+y_{m}$. By Lemma~\ref{lem:bounded} with $j=0$, $\zeta$ is bounded, hence so are $\nu$, $w$, $\dot\theta_{i}$ and, by (\ref{eq:err}), $\xb$. If $m=0$, $x_{e}=\xb$, and $X=x_{e}+X_{m}-E\chi$, $\omega$ and $u$ are bounded. Let $m\geq1$ and suppose that $w^{(i)}$ and $\zeta^{(i)}$ are bounded for $i<j\leq m-1$. By (\ref{eq:err}), $e_{1}^{(j)}=h_{c}^{T}A_{c}^{j}\xb+k^{\ast}\sum_{i<j}h_{c}^{T}A_{c}^{j-1-i}b_{L}w^{(i)}$ is bounded, so $y^{(j)}$ is bounded and, by Lemma~\ref{lem:bounded}, so is $\zeta^{(j)}$. By Lemma~\ref{lem:impl}, $\theta_{m}^{(j)}$ is bounded, and $d_{f}^{(j)}$ is bounded because $j\leq m-1$; thus $w^{(j)}$ is bounded. By induction $w^{(j)}$ is bounded for $j\leq m-1$, so $x_{e}$ in (\ref{eq:xb}), $X=x_{e}+X_{m}-E\chi$, $\omega$, $\zeta^{(m)}$ and $u$ are bounded, and solutions exist for all $t\geq0$.

(iii) In the first case $\dot{d}_{f}\in\mathcal{L}_{1}$ by Lemma~\ref{lem:errg}. If $\rho\geq2$ and $\varphi$ is piecewise constant with finitely many jumps, then after the last jump $\chi$, $d$ and the states of (\ref{eq:df}) converge exponentially to constants, so $\dot{d}_{f}=l_{m}(\xi_{m-1}-\xi_{m})$ is bounded and decays exponentially, hence $\dot{d}_{f}\in\mathcal{L}_{1}$. In either case, integrating (\ref{eq:Vdot}) gives $e_{1}\in\mathcal{L}_{2}$; since $\dot e_{1}$ is bounded by (\ref{eq:scalarerr}), Barbalat's lemma yields $e_{1}(t)\to0$.
\end{proof}

\begin{remark}[Computable residual bound]\label{rem:comp}
The constants $\bar d$ and $\dbar$ of Lemma~\ref{lem:error} involve $\|\theta_{1}^{\ast}\|$, which is unknown. However, (A6) implies $\|\theta_{1}^{\ast}\|\leq\Mth$ and $\bar d\leq\Mth$. For $\rho\geq2$ one may therefore use $\dfb\leq2l_{m}\Mth$ in (\ref{eq:ult}), which gives
\begin{align}
\limsup_{t\to\infty}e_{1}^{2}(t)\leq\frac{4\bar{k}_{p}\Mth^{2}}{\gamma}\left(1+\frac{2l_{m}}{\lambda_{1}}\right), \label{eq:comp}
\end{align}
a bound in terms of $\bar{k}_{p}$, $\Mth$ and design constants only. For $\rho=1$, $\dbar\leq m_{\dot\varphi}+\Mth\|g\|(1+\|\Lambda\|\kappa_{\Lambda}/\lambda_{\Lambda})m_{\varphi}$, and the residual term of (\ref{eq:ult}) is computable when, in addition, a bound $\bar{k}_{p}\geq k_{p}$ and the disturbance bounds $m_{\varphi}$, $m_{\dot\varphi}$ are known.
\end{remark}

\begin{remark}[Bounded disturbances]\label{rem:bdd}
With $\dfb=2l_{m}\bar d$, Theorem~\ref{thm:gen} applies for $\rho\geq2$ to disturbances that are only bounded, such as a square wave. Item (iii) concerns the derivative of an absolutely continuous function, or the integrability of $\dot{d}_{f}$: the classical derivative of a periodic square wave vanishes almost everywhere, yet $\dot{d}_{f}\notin\mathcal{L}_{1}$ and the square wave is attenuated but not rejected. In item (ii), the term of order $\gamma^{-1}$ is the limit as $T\to\infty$; for a fixed $T$ the first term, which does not vanish as $\gamma\to\infty$, is also present. For relative degree one a bounded derivative is required.
\end{remark}

\begin{remark}[Choice of $b$ and of the model]\label{rem:b}
The threshold $b^{\ast}$ involves only the model pole $a_{m}$, the relative degree and the bound $\bar{k}_{p}$, so $b$ can be chosen a priori; the condition $b\geq b^{\ast}$ is sufficient, not necessary. The role of $b$ is to make the tuner faster than the adaptation: its bandwidth is $\gamma b\nu$. The factor $\nu=1+\|\bze\|^{2}$ is the nonlinear damping of \cite{M:1992}; it is what allows the cross terms in Step~3 to be dominated without normalizing the adaptation law. The special form of the reference model in (A4) is what makes (\ref{eq:scalarerr}) scalar, with a known decay coefficient and an input gain $k_{p}$ of known sign and, when required, a known upper bound. For a general model such that $M(s)L(s)$ is SPR the same steps can be carried out with a quadratic form $\xb^{T}P\xb$ obtained from the Meyer--Kalman--Yakubovich lemma, but the threshold for $b$ and the rate then depend on the unknown plant through $P$.
\end{remark}

\begin{remark}[Guaranteed rate]\label{rem:rate}
The rate $\lambda_{1}$ in (\ref{eq:ult}) is the guaranteed exponential rate of the adaptive part $e^{-\lambda_{1}t}V_{0}$ of the bound on $e_{1}^{2}$; the corresponding rate for $|e_{1}|$ is $\lambda_{1}/2$. For $\rho\geq2$ it increases with $\gamma$ only up to $\gamma=4a_{m}/b$ and equals $a_{m}$ beyond that; for $\rho=1$ it equals $a_{m}$ for every $\gamma$. This is a statement about the estimate; in the first-order example of Section~\ref{sec:rd1} the closed-loop poles confirm that the actual decay rate does not grow with $\gamma$. A high gain reduces the residual set and the contribution of the initial parameter mismatch, which is $O(\gamma^{-1})$ in $V_{0}$. The rate $\lambda_{1}$ governs only the adaptive part of the transient: by Lemma~\ref{lem:scalar}, $\varepsilon_{0}(t)=O(e^{-\min\{\lambda_{1},2\lambda_{c}\}t})$ if $\lambda_{1}\neq2\lambda_{c}$ and $\varepsilon_{0}(t)=O(t\,e^{-\lambda_{1}t})$ if $\lambda_{1}=2\lambda_{c}$. The overall transient bound therefore decays at the rate $\min\{\lambda_{1},2\lambda_{c}\}$, or at any rate strictly below it in the case of equality, where $\lambda_{c}$ depends on the plant. When $\epsilon\equiv0$ the rate is $\lambda_{1}$.
\end{remark}

\begin{remark}[Control effort]\label{rem:effort}
Theorem~\ref{thm:gen} gives boundedness of $u$ for each $\gamma$ but, for $\rho\geq2$, no bound that is uniform in $\gamma$. A time-scale argument indicates why. In the fast time $\sigma=\gamma t$ the tuner reads $d\theta_{i}/d\sigma=-b\nu(\theta_{i}-\theta_{i-1})$ and the adaptation law $d\bth/d\sigma=\mathrm{Proj}(\bth,-e_{1}\bze)$, so $d^{j}\theta_{m}/dt^{j}=\gamma^{j}d^{j}\theta_{m}/d\sigma^{j}$, and through (\ref{eq:u}) the control contains terms of size $\gamma^{m}$ times the initial error. This heuristic agrees with the simulations of Section~\ref{sec:sim3}, where the initial peak of $|u|$ grows as $\gamma^{2}$ for $m=2$ when $e_{1}(0)\neq0$, and with the term $\gamma e_{1}(0)/l^{2}$ of Remark~\ref{rem:effort2} for $m=1$. The same structure suggests a strong sensitivity to measurement noise, which is not analysed here. A performance measure that also penalizes the control and its derivative, as the transient cost used in \cite{SF:2004}, would make this trade-off explicit. This is the main practical limitation of the scheme for $\rho\geq2$. For $\rho=1$ the control $u=\bth^{T}\bom$ is continuous wherever $r$ is, and satisfies $|u|\leq\Mth\|\bom\|$.
\end{remark}

\section{Corollaries}\label{sec:cor}

\subsection{First-order plant}

Let $n=1$: $\dot y=a_{p}y+k_{p}(u+\varphi)$ and $M(s)=k_{m}/(s+a_{m})$. There are no filters, $\omega=[y\ \ r]^{T}$, $d=\varphi$, $\dbar=m_{\dot\varphi}$ and $\epsilon\equiv0$.

\begin{corollary}\label{cor:scalar}
(a) Let $a_{p}$ and $k_{p}>0$ be unknown, $u=\bth^{T}\bom$ with $\bom=[y\ \ r\ \ 1]^{T}$, $\dot{\bth}=\mathrm{Proj}(\bth,-\gamma e_{1}\bom)$ and $\Mth\geq(\|\theta^{\ast}\|^{2}+m_{\varphi}^{2})^{1/2}$, where $\theta^{\ast}=[-(a_{p}+a_{m})/k_{p}\ \ k_{m}/k_{p}]^{T}$. Then, for all $t\geq0$,
\begin{align}
e_{1}^{2}(t)&\leq e^{-2a_{m}t}\left(e_{1}^{2}(0)+\frac{k_{p}}{\gamma}\|\bth(0)-\bth^{\ast}(0)\|^{2}\right)\nonumber\\
&\quad+\frac{4k_{p}\Mth}{\gamma}\left(\Mth+\frac{m_{\dot\varphi}}{2a_{m}}\right), \label{eq:scalar}
\end{align}
with $\bth^{\ast}(0)=[\theta^{\ast T}\ -\varphi(0)]^{T}$; the time-averaged squared error satisfies (\ref{eq:ms}) with $c_{\epsilon}=0$, and $e_{1}(t)\to0$ if $\dot\varphi\in\mathcal{L}_{1}$.

(b) Let $a_{p}$ and $k_{p}$ be known, and let only the disturbance channel be adapted:
\begin{align}
u=-\frac{a_{p}+a_{m}}{k_{p}}y+\frac{k_{m}}{k_{p}}r+\bth,\qquad \dot{\bth}=\mathrm{Proj}(\bth,-\gamma e_{1}), \label{eq:u1}
\end{align}
with $\bth\in\R$ and $\Mth\geq m_{\varphi}$. Then (\ref{eq:scalar}) holds with $\|\bth(0)-\bth^{\ast}(0)\|^{2}$ replaced by $(\bth(0)+\varphi(0))^{2}$.
\end{corollary}

\begin{proof}
(a) Since $\epsilon\equiv0$, Step~1 of the proof of Theorem~\ref{thm:gen} with $m=0$ gives $\dot V\leq-2a_{m}e_{1}^{2}+(4k_{p}\Mth/\gamma)|\dot\varphi|$ for $V=e_{1}^{2}+(k_{p}/\gamma)\|\tth\|^{2}$, and Step~4 with rate $2a_{m}$ gives (\ref{eq:scalar}). (b) Here $u-\theta^{\ast T}\omega+d=\bth+\varphi$, the error equation is $\dot e_{1}=-a_{m}e_{1}+k_{p}(\bth+\varphi)$, and the same argument applies with $\tth=\bth+\varphi$ scalar, the regressor equal to $1$ and $|\bth^{\ast}|=|\varphi|\leq\Mth$.
\end{proof}

Case (b) is the simplest setting in which the effect of $\gamma$ can be isolated; it is studied further in Section~\ref{sec:rd1}. Note that the initial-condition term in (\ref{eq:scalar}) involves the parameter error and not only $e_{1}(0)$: with $e_{1}(0)=0$, $\varphi\equiv0$ and $\bth(0)\neq0$ the error does not remain at zero.

\subsection{Relative degree two without tuner}

For $\rho=2$ ($m=1$, $L(s)=s+l$, $\alpha_{0}=l$) the tuner can be omitted, because $\dot{\bth}$ itself is available. The controller is (\ref{eq:zeta}), (\ref{eq:law}) and
\begin{align}
u=\frac{d}{dt}\left(\bth^{T}\bze\right)+l\,\bth^{T}\bze=\bth^{T}\bom+\dot{\bth}^{T}\bze, \label{eq:u2}
\end{align}
which, when the projection is inactive, reads $u=\bth^{T}\bom-\gamma e_{1}\|\bze\|^{2}$. Without the last components of $\bom$ and $\bze$ and without projection this is the classical relative-degree-two adaptive law \cite{NA:1989,IS:1996}; it is the formal limit $b\to\infty$ of (\ref{eq:tuner}).

\begin{corollary}\label{cor:rd2}
Let $\rho=2$ and consider the controller (\ref{eq:zeta}), (\ref{eq:law}), (\ref{eq:u2}) under (A1)--(A6), except that the bound $\bar{k}_{p}$ of (A3) is not required. Then all closed-loop signals are bounded, items (ii) and (iii) of Theorem~\ref{thm:gen} hold, and
\begin{align}
e_{1}^{2}(t)\leq e^{-a_{m}t}V_{0}+\varepsilon_{0}(t)+\frac{4k_{p}\Mth}{\gamma}\left(\Mth+\frac{\dfb}{a_{m}}\right), \label{eq:ult2}
\end{align}
with $\dfb=\min\{2l\bar d,\dbar\}$, $\lambda_{1}=a_{m}$ in (\ref{eq:V0}), and $\xb=x_{e}-k^{\ast}b_{c}\tth^{T}\bze$.
\end{corollary}

\begin{proof}
Lemmas~\ref{lem:errg} and \ref{lem:scalar} hold with $\theta_{m}$ replaced by $\bth$, that is, with $w=\tth^{T}\bze$; for $m=1$ absolute continuity of $\bth$ suffices. Step~1 of the proof of Theorem~\ref{thm:gen} without the terms in $\eta_{i}$ gives $\dot V\leq-a_{m}e_{1}^{2}+(4k_{p}\Mth/\gamma)|\dot{d}_{f}|+(2/a_{m})\epsilon^{2}$ for $V=e_{1}^{2}+(k_{p}/\gamma)\|\tth\|^{2}$, and the bounds follow as in Step~4. Boundedness: $e_{1}$ and $y$ are bounded, so $\zeta$ is bounded by Lemma~\ref{lem:bounded}; then $w$, $\xb$, $x_{e}=\xb+k^{\ast}b_{c}w$, $X$, $\omega$, $\dot{\bth}$ and $u$ are bounded.
\end{proof}

\begin{remark}\label{rem:effort2}
In Corollary~\ref{cor:rd2} the term $-\gamma e_{1}\|\bze\|^{2}$ is a high-gain output feedback. Since $\|\bze(0)\|=1/l$, if the projection is inactive at $t=0$ the initial control value is $u(0)=\bth^{T}(0)\bom(0)-\gamma e_{1}(0)/l^{2}$, which grows linearly with $\gamma$ unless $e_{1}(0)=0$. Moreover $u$ contains $\dot{\bth}$ and may be discontinuous at the instants where the projection becomes active, whereas the control (\ref{eq:u}) with tuner does not inherit discontinuities from the projection: it is continuous in time wherever the reference $r$ is. Since (\ref{eq:u2}) contains $\dot{\bth}$, the well-posedness argument of Section~\ref{sec:prob} is applied to the tuner-free loop in the coordinates of Lemma~\ref{lem:errg}, in which $\dot{\bth}$ does not appear on the right-hand side.
\end{remark}

\begin{remark}[Measured derivatives]\label{rem:deriv}
If $e_{L}=L(p)e_{1}$ can be measured, then by (\ref{eq:xe}) and (\ref{eq:markov}) $e_{L}=h_{L}^{T}x_{e}$ with $h_{L}=L(A_{c}^{T})h_{c}$, $(A_{c},b_{c},h_{L})$ realizes $M(s)L(s)$, and the argument of Lemma~\ref{lem:scalar} gives $\dot e_{L}=-a_{m}e_{L}+k_{p}(u-\theta^{\ast T}\omega+d)+\epsilon_{L}(t)$. The relative-degree-one controller with $e_{1}$ replaced by $e_{L}$ in the adaptation law,
\begin{align*}
u=\bth^{T}\bom,\qquad \dot{\bth}=\mathrm{Proj}(\bth,-\gamma e_{L}\bom),
\end{align*}
then satisfies the conclusions of Theorem~\ref{thm:gen} with $m=0$ for $e_{L}$, and $e_{1}=L^{-1}(s)[e_{L}]+\varepsilon$ gives $\limsup|e_{1}|\leq\alpha_{0}^{-1}\limsup|e_{L}|$. This needs no tuner and no high-gain term in the control, but it requires $\rho-1$ derivatives of the output and a bounded $\dot\varphi$. Replacing those derivatives by a linear lead filter $L(s)/(\tau s+1)^{m}$ is not covered by this argument: in simulations of the plant of Section~\ref{sec:sim3} the attenuation was lost beyond $\gamma\approx30$ for $\tau=10^{-2}$~s and beyond $\gamma\approx300$ for $\tau=10^{-3}$~s. Exact differentiators \cite{L:2003,ORBF:2019} are another option, not analysed here.
\end{remark}

\section{Sharpness}\label{sec:sharp}

The examples of this section use known matching parameters and adapt only the disturbance channel, so that the closed loop is linear while the projection is inactive; the same simplification was used in \cite{KHA:2014} to compare MRAC and $\mathcal{L}_{1}$ architectures. They assess how tight Theorem~\ref{thm:gen} is; they do not prove sharpness for every relative degree.

\subsection{Relative degree one}\label{sec:rd1}

Consider the setting of Corollary~\ref{cor:scalar}(b). The closed loop is
\begin{align}
\dot e_{1}&=-a_{m}e_{1}+k_{p}(\bth+\varphi), \label{eq:e1sA}\\
\dot{\bth}&=\begin{cases}-\gamma e_{1}, & \text{if } |\bth|<\Mth \text{ or } e_{1}\bth>0,\\ 0, & \text{otherwise.}\end{cases} \label{eq:thsA}
\end{align}
Inside the ball, (\ref{eq:thsA}) is an integrator: $u$ contains the integral action $-\gamma\int e_{1}$, and
\begin{align}
e_{1}=\frac{k_{p}s}{s^{2}+a_{m}s+k_{p}\gamma}\,\varphi,\qquad \bth=\frac{-k_{p}\gamma}{s^{2}+a_{m}s+k_{p}\gamma}\,\varphi. \label{eq:H}
\end{align}
The poles have real part $-a_{m}/2$ for every $\gamma>a_{m}^{2}/(4k_{p})$ and damping ratio $a_{m}/(2\sqrt{k_{p}\gamma})$, so the transient becomes more oscillatory, not faster, as $\gamma$ grows (compare Remark~\ref{rem:rate}). What distinguishes B-MRAC from a linear integral controller is the projection, which bounds the integrator state and produces the relay limit of Remark~\ref{rem:smc}.

For $\varphi(t)=A\sin(\omega t)$ let $\Delta=[(k_{p}\gamma-\omega^{2})^{2}+a_{m}^{2}\omega^{2}]^{1/2}$ and
\begin{align}
E(\gamma,\omega)=\frac{k_{p}\,\omega A}{\Delta},\qquad \Theta(\gamma,\omega)=\frac{k_{p}\,\gamma A}{\Delta}, \label{eq:E}
\end{align}
the steady-state amplitudes of $e_{1}$ and $\bth$ predicted by (\ref{eq:H}).

\begin{proposition}\label{prop:sin}
Let $\varphi(t)=A\sin(\omega t)$ and $\Theta(\gamma,\omega)<\Mth$. Then every solution of (\ref{eq:e1sA})--(\ref{eq:thsA}) with $|\bth(0)|\leq\Mth$ converges to the periodic solution given by (\ref{eq:H}). In particular $\limsup_{t\to\infty}|e_{1}(t)|=E(\gamma,\omega)$.
\end{proposition}

\begin{proof}
Let $(e_{1}^{\circ},\bth^{\circ})$ be the periodic solution of the linear system (\ref{eq:H}). Since $|\bth^{\circ}(t)|\leq\Theta<\Mth$, it is also a solution of (\ref{eq:e1sA})--(\ref{eq:thsA}). For any other solution let $\delta_{e}=e_{1}-e_{1}^{\circ}$, $\delta_{\theta}=\bth-\bth^{\circ}$ and $U=\delta_{e}^{2}+(k_{p}/\gamma)\delta_{\theta}^{2}$. When the projection is inactive, $\dot U=-2a_{m}\delta_{e}^{2}$. When it is active, $\bth=\pm\Mth$, $\dot{\bth}=0$ and $e_{1}\bth\leq0$; then $\delta_{\theta}$ has the sign of $\bth$, so $\delta_{\theta}e_{1}\leq0$ and
\begin{align*}
\dot U&=-2a_{m}\delta_{e}^{2}+2k_{p}\delta_{\theta}\delta_{e}+2k_{p}\delta_{\theta}e_{1}^{\circ}\\
&=-2a_{m}\delta_{e}^{2}+2k_{p}\delta_{\theta}e_{1}\leq-2a_{m}\delta_{e}^{2}.
\end{align*}
Thus $\delta_{e}\in\mathcal{L}_{2}$ and $\delta_{e},\delta_{\theta}$ are bounded. As $\dot\delta_{e}=-a_{m}\delta_{e}+k_{p}\delta_{\theta}$ is bounded and uniformly continuous, Barbalat's lemma applied to $\delta_{e}$ and to $\dot\delta_{e}$ gives $\delta_{e}\to0$ and $\delta_{\theta}\to0$.
\end{proof}

Three consequences follow from (\ref{eq:E}).

\emph{(a) Order $\gamma^{-1}$ at a fixed frequency.} If $k_{p}\gamma\geq2\omega^{2}$, then $\Delta\geq k_{p}\gamma/2$, so $E\leq2\omega A/\gamma$ and $\Theta\leq2A$. The residual error is proportional to the amplitude $\omega A$ of $\dot\varphi$ divided by $\gamma$.

\emph{(b) Resonance.} At $k_{p}\gamma=\omega^{2}$ one has $E=k_{p}A/a_{m}$, independently of $\gamma$. Therefore no bound of the form $k\sup|\varphi|/\gamma$ with $k$ independent of $\gamma$ can hold, and for a fixed frequency the residual error is not a monotone function of $\gamma$: it grows until $k_{p}\gamma=\omega^{2}$ and decreases afterwards.

\emph{(c) The rate $\gamma^{-1/2}$ is optimal.} Fix $0<m_{1}<\min\{a_{m},1\}\Mth$ and take $\omega=\sqrt{k_{p}\gamma}$, $A=m_{1}/\omega$. Then $\sup|\dot\varphi|=m_{1}$ and $\sup|\varphi|\leq m_{1}$ for $k_{p}\gamma\geq1$, $\Theta=m_{1}/a_{m}<\Mth$, and
\begin{align}
\limsup_{t\to\infty}|e_{1}(t)|=\frac{m_{1}}{a_{m}}\sqrt{\frac{k_{p}}{\gamma}}. \label{eq:tight}
\end{align}
Over the class of disturbances with $|\varphi|\leq m_{1}$ and $|\dot\varphi|\leq m_{1}$, with $m_{1}$ as above, the worst-case residual error is thus exactly of order $\gamma^{-1/2}$, as in (\ref{eq:scalar}).

\subsection{Relative degree two}\label{sec:rd2}

This example refers to the controller of Corollary~\ref{cor:rd2}. Let $M(s)=k_{m}/[(s+a_{m})(s+l)]$, let $\theta^{\ast}$ be known and applied without adaptation, and let only the disturbance channel be adapted: $u=\theta^{\ast T}\omega+\bth+\dot{\bth}/l$ with $\bth\in\R$. For simplicity write $\varphi$ for the equivalent disturbance $d$ (the two coincide when $\theta_{1}^{\ast}=0$) and take initial conditions for which $\epsilon\equiv0$. Then $\bze=1/l$, and (\ref{eq:scalarerr}), (\ref{eq:law}) reduce to
\begin{align}
\dot{e}_{1}&=-a_{m}e_{1}+\frac{k_{p}}{l}\left(\bth+\varphi_{f}\right),\qquad \varphi_{f}=\frac{l}{s+l}\varphi, \label{eq:e1s}\\
\dot{\bth}&=\mathrm{Proj}\left(\bth,-\frac{\gamma}{l}e_{1}\right). \label{eq:ths}
\end{align}
Inside the ball, $u$ contains a proportional and an integral action on $e_{1}$, and
\begin{align}
e_{1}=\frac{k_{p}\,s}{(s+l)(s^{2}+a_{m}s+\omega_{n}^{2})}\,\varphi,\qquad \omega_{n}^{2}=\frac{k_{p}\gamma}{l^{2}}. \label{eq:H2}
\end{align}
For $\varphi(t)=A\sin(\omega t)$ let $\Delta=[(\omega_{n}^{2}-\omega^{2})^{2}+a_{m}^{2}\omega^{2}]^{1/2}$ and
\begin{align}
E=\frac{k_{p}\,\omega A}{\sqrt{l^{2}+\omega^{2}}\,\Delta},\qquad \Theta=\frac{\omega_{n}^{2}\,l\,A}{\sqrt{l^{2}+\omega^{2}}\,\Delta}, \label{eq:E2}
\end{align}
the steady-state amplitudes of $e_{1}$ and $\bth$ given by (\ref{eq:H2}).

\begin{proposition}\label{prop:sin2}
Let $\varphi(t)=A\sin(\omega t)$ and $\Theta<\Mth$. Then every solution of (\ref{eq:e1s})--(\ref{eq:ths}) with $|\bth(0)|\leq\Mth$ converges to the periodic solution given by (\ref{eq:H2}); in particular $\limsup_{t\to\infty}|e_{1}(t)|=E$.
\end{proposition}

\begin{proof}
Let $(e_{1}^{\circ},\bth^{\circ})$ be the periodic solution of the linear system driven by the periodic response $\varphi_{f}^{\circ}$ of the filter. Since $|\bth^{\circ}|\leq\Theta<\Mth$, it also satisfies the equations with projection. The actual filter output is $\varphi_{f}=\varphi_{f}^{\circ}+h$, where $h(t)=h(0)e^{-lt}$ is the transient of the filter. For any solution let $\delta_{e}=e_{1}-e_{1}^{\circ}$, $\delta_{\theta}=\bth-\bth^{\circ}$ and $U=\delta_{e}^{2}+(k_{p}/\gamma)\delta_{\theta}^{2}$. With $\tau=-(\gamma/l)e_{1}$ and $\tau^{\circ}=-(\gamma/l)e_{1}^{\circ}$,
\begin{align*}
\dot U&=-2a_{m}\delta_{e}^{2}+\frac{2k_{p}}{l}\delta_{e}(\delta_{\theta}+h)+\frac{2k_{p}}{\gamma}\delta_{\theta}\left(\mathrm{Proj}(\bth,\tau)-\tau^{\circ}\right)\\
&=-2a_{m}\delta_{e}^{2}+\frac{2k_{p}}{l}\delta_{e}h+\frac{2k_{p}}{\gamma}\delta_{\theta}\left(\mathrm{Proj}(\bth,\tau)-\tau\right)\\
&\leq-a_{m}\delta_{e}^{2}+\frac{k_{p}^{2}}{a_{m}l^{2}}h^{2},
\end{align*}
by (P2) with $\vartheta=\bth^{\circ}$ and Young's inequality. Since $h\in\mathcal{L}_{2}$, $\delta_{e}\in\mathcal{L}_{2}$ with $\delta_{e}$, $\delta_{\theta}$ bounded, and Barbalat's lemma applied to $\delta_{e}$ and to $\dot\delta_{e}=-a_{m}\delta_{e}+(k_{p}/l)(\delta_{\theta}+h)$ gives $\delta_{e}\to0$ and $\delta_{\theta}\to0$.
\end{proof}

\emph{(a) Bounded disturbances: the order $\gamma^{-1/2}$ is attained.} For $\omega=\omega_{n}$ one has $\Delta=a_{m}\omega_{n}$, $\Theta<lA/a_{m}$ and
\begin{align}
E=\frac{k_{p}A}{a_{m}\sqrt{l^{2}+\omega_{n}^{2}}}\geq\frac{l\,A}{\sqrt{2}\,a_{m}}\sqrt{\frac{k_{p}}{\gamma}}\quad\text{for }\omega_{n}\geq l. \label{eq:tight2}
\end{align}
The amplitude $A$ is fixed, so in the class $|\varphi|\leq A$, with $lA/a_{m}<\Mth$, the worst-case residual error is of order $\gamma^{-1/2}$, as in (\ref{eq:ult2}) with $\dfb=2lA$.

\emph{(b) Bounded derivative: a frequency-uniform bound for admissible sinusoids.} Take $A=m_{1}/\omega$. Then $|\dot\varphi|\leq m_{1}$ and $E=k_{p}m_{1}/(\sqrt{l^{2}+\omega^{2}}\,\Delta)$. If $\omega^{2}\leq\omega_{n}^{2}/2$, then $\Delta\geq\omega_{n}^{2}/2$ and $E\leq2k_{p}m_{1}/(l\,\omega_{n}^{2})$. If $\omega^{2}\geq\omega_{n}^{2}/2$, then $\Delta\geq a_{m}\omega$ and $E\leq k_{p}m_{1}/(a_{m}\omega^{2})\leq2k_{p}m_{1}/(a_{m}\omega_{n}^{2})$. In both cases
\begin{align}
E\leq\frac{2\,l\,\max\{1,\,l/a_{m}\}\,m_{1}}{\gamma}. \label{eq:gam1}
\end{align}
This holds for every frequency for which $\Theta<\Mth$; since $A=m_{1}/\omega$ grows as $\omega\to0$, very low frequencies are excluded for a fixed projection radius. In the relative-degree-one example the same family of disturbances yields a residual error of order $\gamma^{-1/2}$. The difference is the low-pass filter in (\ref{eq:e1s}), which attenuates the disturbance at the natural frequency of the adaptation loop.

\emph{(c) Non-monotonicity.} For fixed $\omega$ and $A$ the amplitude $E$ is not monotone in $\gamma$: by (\ref{eq:E2}) its maximum over $\gamma$ is attained exactly at $\omega_{n}=\omega$, that is, at $\gamma=l^{2}\omega^{2}/k_{p}$, provided $\Theta<\Mth$ there.

\subsection{Relative degree three with the tuner}\label{sec:rd3}

Consider now $\rho=3$ with the controller of Section~\ref{sec:ctrl}: $M(s)=k_{m}/[(s+a_{m})L(s)]$, $L(s)=(s+l_{1})(s+l_{2})$, $\theta^{\ast}$ known, only the disturbance channel adapted, and $\epsilon\equiv0$. Then $\bze=1/\alpha_{0}$, $\nu=1+\alpha_{0}^{-2}$ is constant, and with $\beta=\gamma b\nu$ and $\varphi_{f}=\frac{\alpha_{0}}{L(s)}\varphi$,
\begin{align}
\begin{split}
\dot e_{1}&=-a_{m}e_{1}+\frac{k_{p}}{\alpha_{0}}(\theta_{2}+\varphi_{f}),\qquad \dot{\bth}=\mathrm{Proj}\Big(\bth,-\frac{\gamma}{\alpha_{0}}e_{1}\Big),\\
\dot\theta_{1}&=-\beta(\theta_{1}-\bth),\qquad \dot\theta_{2}=-\beta(\theta_{2}-\theta_{1}).
\end{split} \label{eq:ex3}
\end{align}
While the projection is inactive this is a linear system with
\begin{align}
\begin{split}
e_{1}&=\frac{k_{p}\,s}{L(s)D(s)}\,\varphi,\qquad \omega_{n}^{2}=\frac{k_{p}\gamma}{\alpha_{0}^{2}},\\
D(s)&=s^{2}+a_{m}s+\frac{\omega_{n}^{2}\beta^{2}}{(s+\beta)^{2}}.
\end{split} \label{eq:H3}
\end{align}

\begin{proposition}\label{prop:sin3}
Let $b\geq b^{\ast}$ with $\bar{k}_{p}=k_{p}$, $\gamma\geq3k_{p}/(\alpha_{0}^{2}\nu^{2}b^{2})$ and $\varphi(t)=A\sin(\omega t)$. The linear system (\ref{eq:ex3}) without projection is asymptotically stable, and the amplitude $E=k_{p}\omega A/(|L(j\omega)||D(j\omega)|)$ of $e_{1}$ in its periodic solution satisfies, for every $\omega>0$,
\begin{align}
E\leq\frac{c_{3}A}{\gamma},\qquad c_{3}=(l_{1}l_{2})^{2}\max\Big\{\frac{2}{l_{1}+l_{2}},\ \frac{96}{23\,a_{m}}\Big\}. \label{eq:E3}
\end{align}
Moreover $\gamma E\to\alpha_{0}^{2}\omega A/|L(j\omega)|$ as $\gamma\to\infty$ for fixed $\omega$, so the order $\gamma^{-1}$ is attained. Finally, let $\Theta=\omega_{n}^{2}\alpha_{0}A/(|L(j\omega)||D(j\omega)|)$ be the amplitude of $\bth$ in the periodic solution. If $2\Theta\leq\Mth$, the periodic solution is a solution of (\ref{eq:ex3}) with projection, and every solution of (\ref{eq:ex3}) with $|\bth(0)|\leq\Mth$ and $\theta_{1}(0)=\theta_{2}(0)=\bth(0)$ converges to it.
\end{proposition}

\begin{proof}
Stability: the difference of two solutions driven by the same $\varphi_{f}$ satisfies (\ref{eq:ex3}) with $\varphi_{f}=0$, and the computation in the proof of Theorem~\ref{thm:gen} gives $\dot U\leq-a_{m}\delta_{e}^{2}-(k_{p}b/4)\nu S_{\delta}$ for the corresponding function $U$; by LaSalle's invariance principle the origin of this linear system is asymptotically stable. Amplitude: with $x=\omega^{2}/\beta^{2}$,
\begin{align*}
\mathrm{Re}\,D(j\omega)&=-\omega^{2}+\omega_{n}^{2}\frac{1-x}{(1+x)^{2}}\geq\omega_{n}^{2}-\omega^{2}\Big(1+\frac{3\omega_{n}^{2}}{\beta^{2}}\Big),\\
\mathrm{Im}\,D(j\omega)&=\omega\Big(a_{m}-\frac{2\omega_{n}^{2}\beta^{3}}{(\beta^{2}+\omega^{2})^{2}}\Big)\geq\omega\Big(a_{m}-\frac{2\omega_{n}^{2}}{\beta}\Big),
\end{align*}
using $(1-x)/(1+x)^{2}\geq1-3x$. The condition on $\gamma$ is $3\omega_{n}^{2}\leq\beta^{2}$, and $2\omega_{n}^{2}/\beta=2k_{p}/(\alpha_{0}^{2}\nu b)\leq2k_{p}/b\leq a_{m}/24$ because $\alpha_{0}^{2}\nu\geq1$ and $b\geq48k_{p}/a_{m}$. If $\omega\leq\omega_{n}/2$, then $|D|\geq\mathrm{Re}\,D\geq\omega_{n}^{2}/2$ and $E\leq2\alpha_{0}^{2}A\,\omega/(|L(j\omega)|\gamma)$. If $\omega\geq\omega_{n}/2$, then $|D|\geq(23a_{m}/24)\omega$ and $|L(j\omega)|\geq\omega^{2}\geq\omega_{n}^{2}/4$, so $E\leq96\alpha_{0}^{2}A/(23a_{m}\gamma)$. The supremum of $\omega/|L(j\omega)|$ is attained at $\omega=\sqrt{l_{1}l_{2}}$ and equals $1/(l_{1}+l_{2})$, which gives $c_{3}$. The limit follows from $D(j\omega)/\omega_{n}^{2}\to1$.

Convergence with projection: let $(e_{1}^{\circ},\bth^{\circ},\theta_{1}^{\circ},\theta_{2}^{\circ})$ be the periodic solution; $|\bth^{\circ}|\leq\Theta$ and, since $\theta_{1}^{\circ}=\frac{\beta}{s+\beta}\bth^{\circ}$, also $|\theta_{1}^{\circ}|\leq\Theta$, so the periodic solution, driven by the periodic response $\varphi_{f}^{\circ}$ of the filter, satisfies (\ref{eq:ex3}) with projection. The actual filter output is $\varphi_{f}=\varphi_{f}^{\circ}+h$, with $h$ an exponentially decaying transient. For any solution let $\delta$ denote differences from the periodic one, $\tau=-(\gamma/\alpha_{0})e_{1}$, and $U=\delta_{e}^{2}+(k_{p}/\gamma)(\delta_{\theta}^{2}+\delta_{\eta_{1}}^{2}+\delta_{\eta_{2}}^{2}/2)$. Repeating Steps~1--3 of the proof of Theorem~\ref{thm:gen} for the differences, with $(k_{p}/\alpha_{0})h$ in the role of $\epsilon$, the only new terms are those in which $\mathrm{Proj}(\bth,\tau)-\tau$ appears:
\begin{align*}
\dot U&\leq-a_{m}\delta_{e}^{2}-\frac{k_{p}b}{4}\nu S_{\delta}+\frac{2k_{p}^{2}}{a_{m}\alpha_{0}^{2}}h^{2}\\
&\quad+\frac{2k_{p}}{\gamma}\left(\delta_{\theta}-\delta_{\eta_{1}}\right)\left(\mathrm{Proj}(\bth,\tau)-\tau\right).
\end{align*}
The last factor is nonzero only if $\bth=\pm\Mth$, and then it has the sign of $-\bth$. Since $\theta_{1}$ is a filtered version of $\bth$ starting at $\bth(0)$, $|\theta_{1}|\leq\Mth$. For $\bth=\Mth$, $\delta_{\theta}-\delta_{\eta_{1}}=(2\bth-\theta_{1})-(2\bth^{\circ}-\theta_{1}^{\circ})\geq\Mth-|2\bth^{\circ}-\theta_{1}^{\circ}|$. Since $2\bth^{\circ}-\theta_{1}^{\circ}=\frac{2s+\beta}{s+\beta}\bth^{\circ}$ has amplitude $\Theta[(\beta^{2}+4\omega^{2})/(\beta^{2}+\omega^{2})]^{1/2}\leq2\Theta\leq\Mth$, this is nonnegative; the case $\bth=-\Mth$ is symmetric. Hence the last term is nonpositive and, since $h\in\mathcal{L}_{2}$, $\delta_{e}\in\mathcal{L}_{2}$ and $S_{\delta}\in\mathcal{L}_{1}$. Barbalat's lemma applied to $\delta_{e}$, $\delta_{\eta_{i}}$ and $\dot\delta_{e}=-a_{m}\delta_{e}+(k_{p}/\alpha_{0})(\delta_{\theta_{2}}+h)$ gives $\delta_{e}\to0$, $\delta_{\eta_{i}}\to0$ and $\delta_{\theta}=\delta_{\theta_{2}}-\delta_{\eta_{1}}-\delta_{\eta_{2}}\to0$.
\end{proof}

Hence, in this example, every sinusoid of amplitude $A$ with $2\Theta\leq\Mth$ yields an error of order $\gamma^{-1}$, uniformly in the frequency: the extra lag $\alpha_{0}/L(s)$, of relative degree two, attenuates the disturbance at the resonance $\omega\approx\omega_{n}$ by a factor of order $\gamma^{-1}$. Heuristically, with $m$ lags the attenuation at resonance is of order $\gamma^{-m/2}$ while at a fixed frequency it remains $\gamma^{-1}$, which suggests the order $\gamma^{-\min\{1,m/2\}}$; this was proved here only for $m=1$ without tuner and for $m=2$. The same estimates cover sinusoids with bounded derivative. For $A=m_{1}/\omega$ one has $E=k_{p}m_{1}/(|L(j\omega)||D(j\omega)|)$. If $\omega\leq\omega_{n}/2$, then $|D|\geq\omega_{n}^{2}/2$ and $|L(j\omega)|\geq\alpha_{0}$, so $E\leq2\alpha_{0}m_{1}/\gamma$; if $\omega\geq\omega_{n}/2$, then $|L(j\omega)|\geq\omega^{2}$ and $|D|\geq(23a_{m}/24)\omega$, so $E\leq24k_{p}m_{1}/(23a_{m}\omega^{3})\leq192k_{p}m_{1}/(23a_{m}\omega_{n}^{3})$. Hence
\begin{align}
E\leq\max\Big\{\frac{2\alpha_{0}m_{1}}{\gamma},\ \frac{192\,\alpha_{0}^{3}m_{1}}{23\,a_{m}\sqrt{k_{p}}\,\gamma^{3/2}}\Big\}, \label{eq:E3d}
\end{align}
which is of order $\gamma^{-1}$, and $\gamma E\to\alpha_{0}^{2}m_{1}/|L(j\omega)|>0$ for fixed $\omega$. As in Section~\ref{sec:rd2}, this refers to frequencies for which $2\Theta\leq\Mth$. Table~\ref{tab:orders} summarizes the examples. For $\rho\geq3$ the order $\gamma^{-1/2}$ of Theorem~\ref{thm:gen} is therefore not attained by sinusoids in this example; whether the general bound can be improved to $\gamma^{-1}$ for $\rho\geq3$, with unknown parameters and arbitrary bounded disturbances, is an open question.

\begin{table}[t]
\caption{Worst-case order of the steady-state error for sinusoidal disturbances in the examples of Section~\ref{sec:sharp} ($\rho=2$ without tuner, $\rho=3$ with tuner), and order guaranteed by Theorem~\ref{thm:gen}. The entry marked $\dagger$ lies outside the disturbance class of Theorem~\ref{thm:gen}.}
\label{tab:orders}
\centering
\begin{tabular}{lccc}
\toprule
 & $\rho=1$ & $\rho=2$ & $\rho=3$\\
\midrule
$|\varphi|\leq A$ & $\gamma^{0\,\dagger}$ & $\gamma^{-1/2}$ & $\gamma^{-1}$\\
$|\dot\varphi|\leq m_{1}$ & $\gamma^{-1/2}$ & $\gamma^{-1}$ & $\gamma^{-1}$\\
Theorem~\ref{thm:gen} & $\gamma^{-1/2}$ ($\dot\varphi$ bounded) & $\gamma^{-1/2}$ & $\gamma^{-1/2}$\\
\bottomrule
\end{tabular}
\end{table}

\section{Simulation Results}\label{sec:sim}

\subsection{Examples of Section~\ref{sec:sharp}}

\begin{figure}[t]
\centering
\includegraphics[width=0.69\columnwidth]{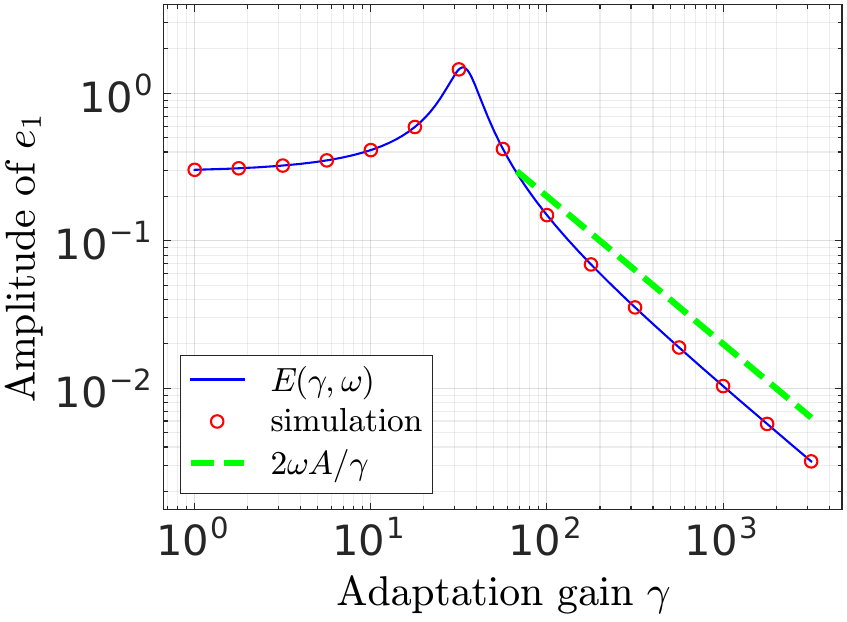}
\caption{First-order plant, $\varphi(t)=\sin(10t)$: steady-state amplitude of $e_{1}$ versus adaptation gain. Solid: (\ref{eq:E}); circles: simulation; dashed: the bound $2\omega A/\gamma$, valid for $k_{p}\gamma\geq2\omega^{2}$.}
\label{fig:first}
\end{figure}

For Corollary~\ref{cor:scalar}(b) let $a_{p}=1$, $k_{p}=3$, $a_{m}=2$, $k_{m}=2$, $\Mth=10$, $r(t)=1$, $y(0)=0.5$, $\bth(0)=0$ and $\varphi(t)=\sin(10t)$. Figure~\ref{fig:first} compares the simulated steady-state amplitude of $e_{1}$ with $E(\gamma,\omega)$ in (\ref{eq:E}). The amplitudes for $\gamma=1$, $10$, $100$ and $1000$ are $0.303$, $0.412$, $0.149$ and $0.0103$: the error increases from $\gamma=1$ to $\gamma=10$, peaks at $k_{p}\gamma=\omega^{2}$ ($\gamma\approx33$) with the value $k_{p}A/a_{m}=1.5$, and decays as $\gamma^{-1}$ afterwards. The agreement with (\ref{eq:E}) persists for the largest gains, for which the projection is active during the transient, as predicted by Proposition~\ref{prop:sin}. For the constant disturbance $\varphi(t)=1$ the error converges to zero for every gain; the transient becomes more oscillatory as $\gamma$ grows, in agreement with the damping ratio $a_{m}/(2\sqrt{k_{p}\gamma})$.

\begin{figure}[t]
\centering
\includegraphics[width=0.69\columnwidth]{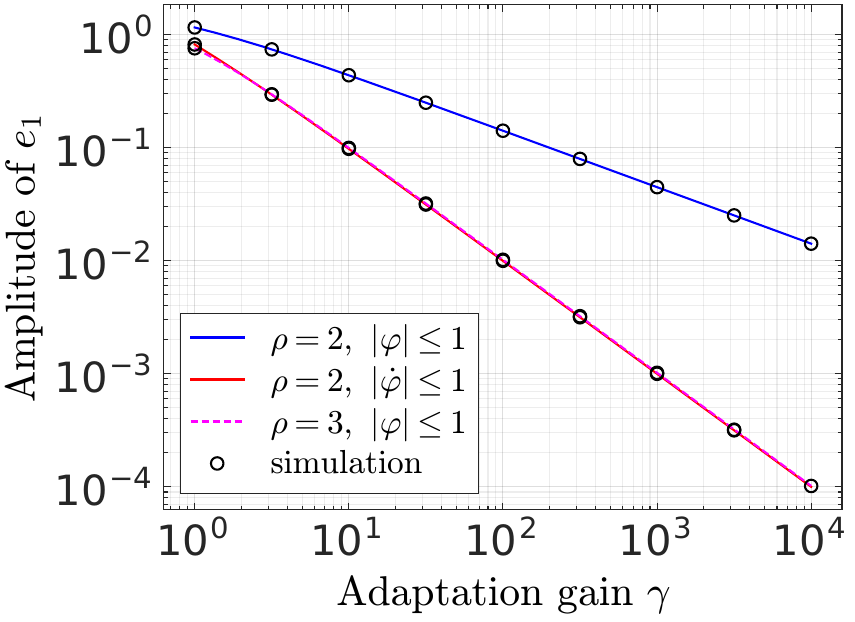}
\caption{Examples of Sections~\ref{sec:rd2} and \ref{sec:rd3}: steady-state amplitude of $e_{1}$ for the worst sinusoid in each class versus adaptation gain. Lines: (\ref{eq:E2}) and (\ref{eq:H3}); circles: simulation. The two lower curves nearly coincide.}
\label{fig:scalar2}
\end{figure}

Figure~\ref{fig:scalar2} shows the worst-case amplitude for the examples of Sections~\ref{sec:rd2} and \ref{sec:rd3}, with $k_{p}=2$, $a_{m}=1$, $l=l_{1}=l_{2}=1$ and $\Mth=3$. For $\rho=2$ the disturbance is at the natural frequency $\omega_{n}$, with unit amplitude (order $\gamma^{-1/2}$) and with unit derivative amplitude (order $\gamma^{-1}$). For $\rho=3$, with $b=b^{\ast}=96$, the frequency that maximizes $E$ for unit amplitude was found numerically; the worst frequency is close to $\omega_{n}$ and the product $\gamma E$ tends to $1.02$, which agrees with the resonance value $\alpha_{0}^{2}/(a_{m}-2k_{p}/(\alpha_{0}^{2}\nu b))=1.021$ and is below the constant $c_{3}=4.17$ of (\ref{eq:E3}). In these runs $\Theta\leq0.64$, so the condition $2\Theta\leq\Mth$ of Proposition~\ref{prop:sin3} holds. Simulated and predicted amplitudes agree to within $2\%$, including the cases in which the projection is active during the transient.

\subsection{Third-order plant with relative degree three}\label{sec:sim3}

Consider the unstable plant $W(s)=2/(s^{3}+s^{2}-2)$, with poles at $1$ and $-1\pm j$, the reference model $M(s)=1/(s+1)^{3}$ and $L(s)=(s+1)^{2}$, so that $m=2$, $k_{m}=a_{m}=1$, $\alpha_{0}=1$, $\alpha_{1}=2$ and $l_{m}=1$. The filters have $\det(sI-\Lambda)=(s+1)(s+2)$ and $(sI-\Lambda)^{-1}g=[1\ \ s]^{T}/\det(sI-\Lambda)$. The matching vector, unknown to the controller, is $\theta^{\ast}=[-7\ -2\ -4.5\ -1\ \ 4\ \ 0.5]^{T}$, with $\|\theta^{\ast}\|=9.51$; it was computed from the matching equation and verified through the frequency response of $(A_{c},b_{c},h_{c})$. Here $W_{f}(s)=-(2s+7)/[(s+1)(s+2)]$, whose impulse response $-5e^{-t}+3e^{-2t}$ has $\mathcal{L}_{1}$ norm $3.5$, so $\bar d=4.5$ for $|\varphi|\leq1$; then $(\|\theta^{\ast}\|^{2}+\bar d^{\,2})^{1/2}=10.52$ and $\Mth=12$ satisfies (A6). With $\bar{k}_{p}=k_{p}=2$, (\ref{eq:bstar}) gives $b^{\ast}=8\kappa_{2}\bar{k}_{p}/a_{m}=96$, and $b=96$ is used. The reference is $r(t)=1$, the plant is simulated in the controllable canonical form $\dot{x}_{1}=x_{2}$, $\dot{x}_{2}=x_{3}$, $\dot{x}_{3}=2x_{1}-x_{3}+u+\varphi$, $y=2x_{1}$, with $x_{p}(0)=[0.1\ 0\ 0]^{T}$, and the filters, the tuner and $\bth$ start at zero. Unless stated otherwise the reference model starts at rest, so that $e_{1}(0)=0.2$. Because the tuner makes the closed loop stiff, a variable-step integrator that switches automatically between nonstiff and stiff methods (LSODA, relative tolerance $10^{-8}$) was used. The error equations (\ref{eq:err}) and (\ref{eq:scalarerr}) were checked numerically, by integrating (\ref{eq:err}) alongside the closed loop and comparing with $\xb$ computed from (\ref{eq:xb}) and with $\epsilon$ computed from its definition; they agree to integration accuracy.

\begin{figure}[t]
\centering
\includegraphics[width=0.69\columnwidth]{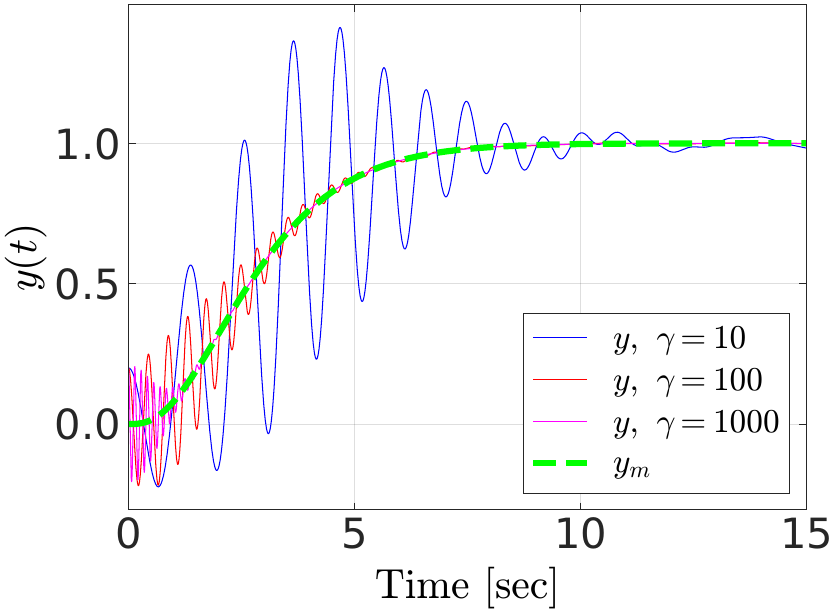}
\caption{Relative degree three, $\varphi(t)=\sin(2t)$: output $y$ for three adaptation gains and model output $y_{m}$ (dashed). The case $\gamma=1$, whose transient is much larger, is not shown.}
\label{fig:tuner}
\end{figure}

\begin{figure}[t]
\centering
\includegraphics[width=0.69\columnwidth]{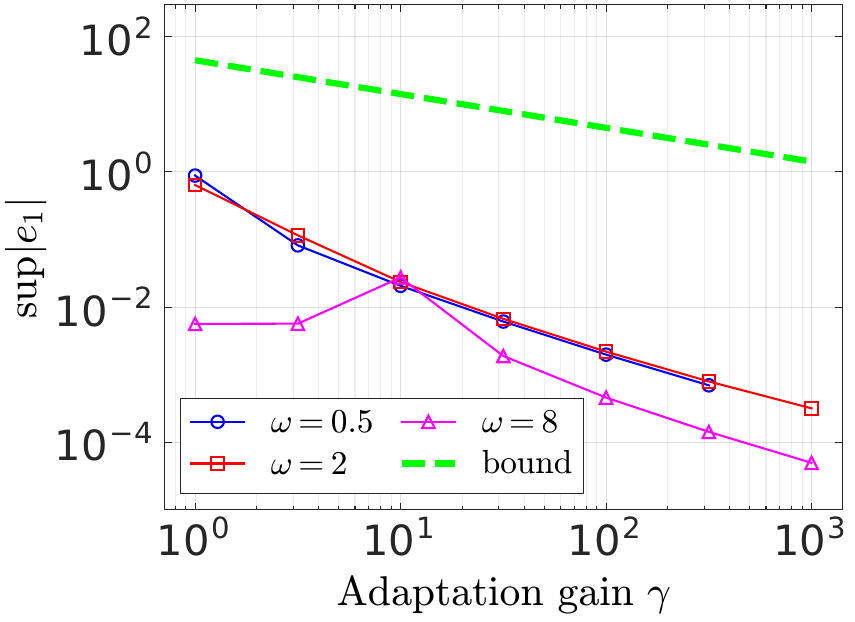}
\caption{Relative degree three, $\varphi(t)=\sin(\omega t)$, $\omega$ in rad/s: steady-state error versus adaptation gain. Dashed: residual bound of (\ref{eq:ult}).}
\label{fig:sweep}
\end{figure}

\begin{figure*}[t]
\centering
\begin{tabular}{@{}c@{\hspace{3mm}}c@{\hspace{3mm}}c@{}}
\includegraphics[width=0.62\columnwidth]{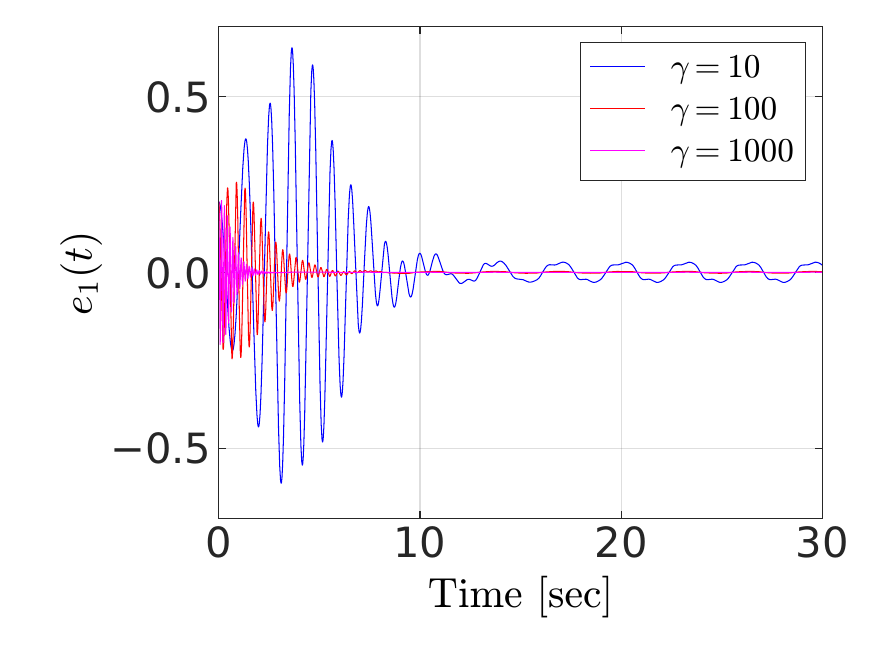} & \includegraphics[width=0.62\columnwidth]{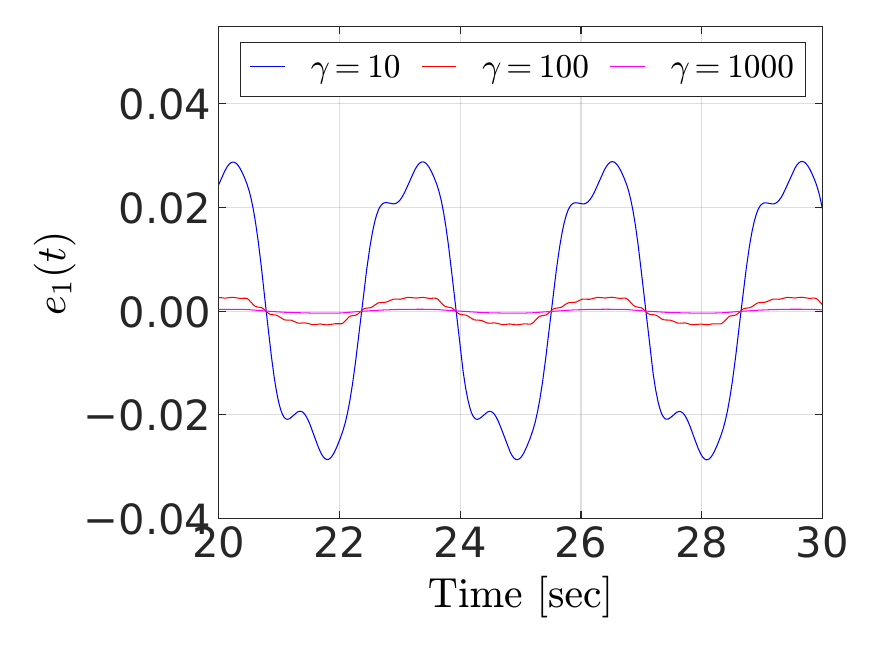} & \includegraphics[width=0.62\columnwidth]{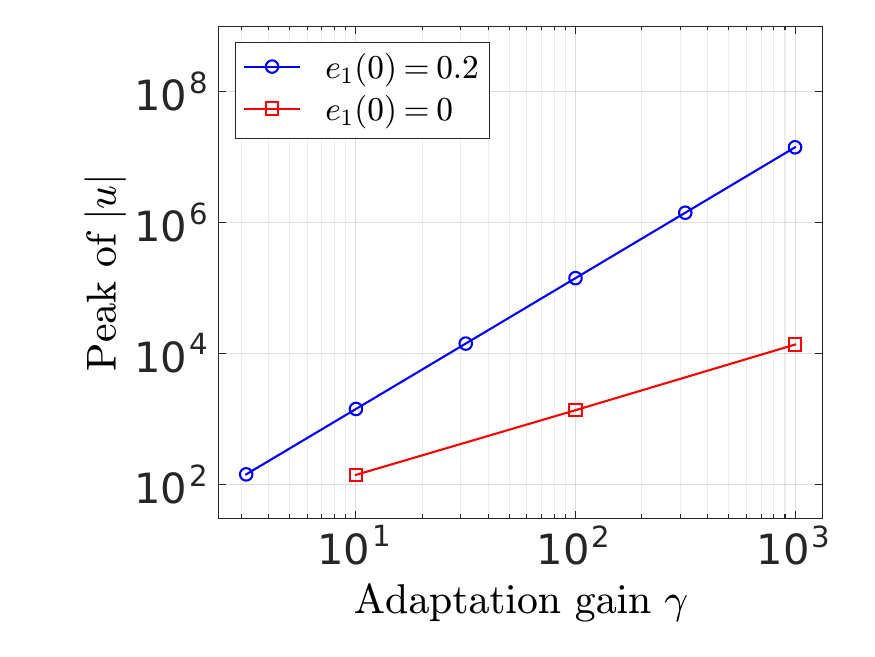}\\[-1mm]
{\footnotesize (a)} & {\footnotesize (b)} & {\footnotesize (c)}
\end{tabular}
\caption{Relative degree three. (a), (b) Square-wave disturbance $\varphi(t)=\sgn(\sin 2t)$: output error $e_{1}(t)$ for three adaptation gains, over the whole run and in steady state on an enlarged vertical scale. (c) Largest value of $|u|$ over the run versus adaptation gain, with the reference model at rest and with the reference model initialized so that $e_{1}(0)=0$.}
\label{fig:square}
\end{figure*}

Figure~\ref{fig:tuner} shows the output for $\varphi(t)=\sin(2t)$ and $\gamma=10$, $100$ and $1000$. The steady-state values of $\sup|e_{1}|$, measured over $t\in[30,40]$~s, are $0.64$, $0.024$, $0.0022$ and $0.00032$ for $\gamma=1$, $10$, $100$ and $1000$. Figure~\ref{fig:sweep} shows the steady-state error versus $\gamma$ for three frequencies, together with the residual bound of (\ref{eq:ult}), which is $44.9/\sqrt{\gamma}$ for $\dfb=9$ and $\lambda_{1}=a_{m}$; the bound (\ref{eq:comp}), which uses no knowledge of $\theta^{\ast}$, is $58.8/\sqrt{\gamma}$. Inequality (\ref{eq:ult}), including the term $\varepsilon_{0}$, holds along all simulated trajectories, with a margin of at least a factor of $50$ in $e_{1}^{2}$; in steady state the bound exceeds the measured $|e_{1}|$ by a factor between $70$ and $4400$. For large gains the measured error decays approximately as $\gamma^{-1}$, as in the example of Section~\ref{sec:rd3}, and for $\omega=8$~rad/s it is not monotone in $\gamma$. For the constant disturbance $\varphi(t)=1$ the error decays to zero, as stated in Theorem~\ref{thm:gen}(iii). Figure~\ref{fig:square} shows the error for the square wave $\varphi(t)=\sgn(\sin2t)$, which is bounded but not absolutely continuous (Remark~\ref{rem:bdd}): the steady-state values are $0.029$, $0.0027$ and $0.00038$ for $\gamma=10$, $100$ and $1000$.

The control effort is the weak point (Remark~\ref{rem:effort}). With the model at rest, $|u|$ has a spike within the first milliseconds whose height was $1.41\times10^{3}$, $1.41\times10^{5}$ and $1.41\times10^{7}$ for $\gamma=10$, $100$ and $1000$, that is, about $14\,\gamma^{2}$ (Figure~\ref{fig:square}(c)). The spike is caused by the initial error: when the reference model is initialized at the equilibrium that corresponds to a constant reference equal to the measured $y(0)=0.2$, that is, $y_{m}(0)=y(0)$ with $\dot y_{m}(0)=\ddot y_{m}(0)=0$, and $r(t)=1$ is applied from $t=0$, then $e_{1}(0)=0$ and the spike disappears. In that case, however, a fast oscillation builds up slowly and then dies out (between $5$ and $30$~s for $\gamma=100$), during which $|e_{1}|$ reaches $0.55$, $0.15$ and $0.046$ and $|u|$ reaches $139$, $1.35\times10^{3}$ and $1.36\times10^{4}$, about $14\gamma$. Tightening the integration tolerances by two and by four orders of magnitude changed the height of the initial spike by less than $0.1\%$; for the initialized model this check was completed only for $\gamma=10$, with the same result. After the transient $|u|\approx2$ for all gains with the sinusoidal disturbance.

\section{Conclusions}\label{sec:concl}

The effect of a matched input disturbance on B-MRAC was quantified for uncertain plants of arbitrary order and arbitrary relative degree, by output feedback. Treating the disturbance as a time-varying parameter, and using a high-order tuner when the relative degree exceeds one, the tracking error is bounded by an exponentially decaying transient plus a residual of order $\gamma^{-1/2}$. With a reference model whose product with the lead polynomial is first order, the output error obeys a scalar equation with a known decay coefficient and an input gain of known sign and, when required, a known upper bound, so the tuner gain and a residual bound are explicit in terms of design constants, the projection radius and an upper bound on the high-frequency gain. The transient bound decays exponentially, at a rate limited by the model pole and by the internal modes of the plant and filters. The asymptotic time-averaged squared error is bounded by a term of order $\gamma^{-1}$, and absolutely continuous disturbances with integrable derivative are rejected exactly; for $\rho\geq2$ piecewise-constant disturbances with finitely many jumps are rejected as well. The first-order plant and the relative-degree-two controller without tuner follow as corollaries.

The examples delimit how tight this is. The order $\gamma^{-1/2}$ is attained for relative degree one, by disturbances with bounded derivative tuned to the natural frequency of the adaptation loop, and for relative degree two without tuner, by bounded disturbances. A sinusoid of fixed frequency gives an error of order $\gamma^{-1}$ only after the gain exceeds a frequency-dependent threshold, and below that threshold a larger gain may increase the error. In the relative-degree-three example the worst sinusoid already gives order $\gamma^{-1}$, so the general bound may not be sharp for $\rho\geq3$; this is open.

Several limitations should be kept in mind. The bounds are conservative by orders of magnitude in the examples. The guaranteed convergence rate saturates as the gain grows: it never exceeds the model pole $a_{m}$. The reference model is restricted to the form (A4). For relative degree greater than one the transient control effort grows quickly with $\gamma$: the theory guarantees boundedness for each gain but no uniform bound, and in the relative-degree-three simulation the peak control effort grows approximately as $\gamma^{2}$ when the initial tracking error is nonzero, and still approximately as $\gamma$ when the reference model is initialized to cancel that error. Sensitivity to measurement noise was not studied. Bounds on the control effort that are uniform in $\gamma$, possibly with saturation of the control signal, sharp orders for $\rho\geq3$, and a rigorous treatment of the limiting relation with sliding mode control are topics for future work.

\bmsubsection*{Author Contributions}

Both authors contributed to the conception of the work, the analysis and the writing of the manuscript, and approved the final version.

\bmsubsection*{Acknowledgments}

The authors thank the Brazilian funding agencies CAPES (Finance Code 001), CNPq and FAPERJ for their financial support.

\bmsubsection*{Conflicts of Interest}

The authors declare no conflicts of interest.

\bmsubsection*{Data Availability Statement}

The simulation code and data are available from the corresponding author upon reasonable request.

\bibliography{bmrac}

\begin{thebibliography}{34}
\providecommand{\natexlab}[1]{#1}
\providecommand{\url}[1]{\texttt{#1}}
\expandafter\ifx\csname urlstyle\endcsname\relax
  \providecommand{\doi}[1]{doi: #1}\else
  \providecommand{\doi}{doi: \begingroup \urlstyle{rm}\Url}\fi

\bibitem[\protect\citeauthoryear{Narendra and Annaswamy}{Narendra and
  Annaswamy}{}]{NA:1989}
K.~S. Narendra, and A.~M. Annaswamy. 1989.
\newblock {\it Stable Adaptive Systems}.
\newblock Englewood Cliffs, NJ: Prentice Hall.

\bibitem[\protect\citeauthoryear{Ioannou and Sun}{Ioannou and Sun}{}]{IS:1996}
P.~A. Ioannou, and J.~Sun. 1996.
\newblock {\it Robust Adaptive Control}.
\newblock Upper Saddle River, NJ: Prentice Hall.

\bibitem[\protect\citeauthoryear{Barkana}{Barkana}{}]{B:2014}
I.~Barkana.
\newblock ``Simple adaptive control -- a stable direct model reference adaptive
  control methodology -- brief survey.''
\newblock {\it International Journal of Adaptive Control and Signal
  Processing\/}~28, no. 7--8 (2014): 567--603.

\bibitem[\protect\citeauthoryear{Ioannou, Annaswamy, Narendra, Jafari, Rudd,
  Ortega, and Boskovic}{Ioannou et~al.}{}]{IANJROB:2014}
P.~A. Ioannou, A.~M. Annaswamy, K.~S. Narendra, S.~Jafari, L.~Rudd, R.~Ortega,
  and J.~Boskovic.
\newblock ``{$\mathcal{L}_1$}-adaptive control: Stability, robustness, and
  interpretations.''
\newblock {\it IEEE Transactions on Automatic Control\/}~59, no. 11 (2014):
  3075--3080.

\bibitem[\protect\citeauthoryear{Kharisov, Hovakimyan, and
  {\AA}str{\"o}m}{Kharisov et~al.}{}]{KHA:2014}
E.~Kharisov, N.~Hovakimyan, and K.~J. {\AA}str{\"o}m.
\newblock ``Comparison of architectures and robustness of model reference
  adaptive controllers and {$\mathcal{L}_1$} adaptive controllers.''
\newblock {\it International Journal of Adaptive Control and Signal
  Processing\/}~28, no. 7--8 (2014): 633--663.

\bibitem[\protect\citeauthoryear{Hsu, Battistel, and Nunes}{Hsu
  et~al.}{}]{HBN:2014}
L.~Hsu, A.~Battistel, and E.~V.~L. Nunes. 2014.
\newblock ``Extended binary model reference adaptive control overcomes
  limitations of {L1} adaptive control.'' In {\it Proceedings of the 19th
  IFAC World Congress}, 6920--6925.
\newblock Cape Town.

\bibitem[\protect\citeauthoryear{Sanei and French}{Sanei and
  French}{}]{SF:2004}
A.~Sanei, and M.~French.
\newblock ``Towards a performance theory of robust adaptive control.''
\newblock {\it International Journal of Adaptive Control and Signal
  Processing\/}~18, no. 4 (2004): 403--421.

\bibitem[\protect\citeauthoryear{Datta and Ioannou}{Datta and
  Ioannou}{}]{DI:1995}
A.~Datta, and P.~A. Ioannou.
\newblock ``Directly computable {$L_2$} and {$L_\infty$} performance bounds for
  {M}orse's dynamic certainty equivalence adaptive controller.''
\newblock {\it International Journal of Adaptive Control and Signal
  Processing\/}~9, no. 5 (1995): 423--432.

\bibitem[\protect\citeauthoryear{Hsu, Lizarralde, and Ara{\'u}jo}{Hsu
  et~al.}{}]{HLA:1997}
L.~Hsu, F.~Lizarralde, and A.~D. Ara{\'u}jo.
\newblock ``New results on output-feedback variable structure model-reference
  adaptive control: Design and stability analysis.''
\newblock {\it IEEE Transactions on Automatic Control\/}~42, no. 3 (1997):
  386--393.

\bibitem[\protect\citeauthoryear{Oliveira, Peixoto, Nunes, and Hsu}{Oliveira
  et~al.}{}]{OPNH:2007}
T.~R. Oliveira, A.~J. Peixoto, E.~V.~L. Nunes, and L.~Hsu.
\newblock ``Control of uncertain nonlinear systems with arbitrary relative
  degree and unknown control direction using sliding modes.''
\newblock {\it International Journal of Adaptive Control and Signal
  Processing\/}~21, no. 8--9 (2007): 692--707.

\bibitem[\protect\citeauthoryear{Nunes, Peixoto, Oliveira, and Hsu}{Nunes
  et~al.}{}]{NPOH:2014}
E.~V.~L. Nunes, A.~J. Peixoto, T.~R. Oliveira, and L.~Hsu.
\newblock ``Global exact tracking for uncertain {MIMO} linear systems by output
  feedback sliding mode control.''
\newblock {\it Journal of the Franklin Institute\/}~351, no. 4 (2014):
  2015--2032.

\bibitem[\protect\citeauthoryear{Levant}{Levant}{}]{L:2003}
A.~Levant.
\newblock ``Higher-order sliding modes, differentiation and output-feedback
  control.''
\newblock {\it International Journal of Control\/}~76, no. 9/10 (2003):
  924--941.

\bibitem[\protect\citeauthoryear{Oliveira, Rodrigues, Battistel, and
  Fridman}{Oliveira et~al.}{}]{ORBF:2019}
T.~R. Oliveira, V.~H.~P. Rodrigues, A.~Battistel, and L.~Fridman.
\newblock ``Multivariable extension of global finite-time {HOSM} based
  differentiator for output-feedback unit vector and smooth binary control.''
\newblock {\it Asian Journal of Control\/}~21, no. 1 (2019): 3--20.

\bibitem[\protect\citeauthoryear{Hsu, Cunha, Costa, Lizarralde, Nunes,
  Oliveira, and Peixoto}{Hsu et~al.}{}]{HCCLNOP:2024}
L.~Hsu, J.~P. V.~S. Cunha, R.~R. Costa, F.~Lizarralde, E.~V.~L. Nunes, T.~R.
  Oliveira, and A.~J. Peixoto.
\newblock ``Nyquist criterion for chattering avoidance and global stability in
  observer-based sliding-mode control with parasitics.''
\newblock {\it Journal of the Franklin Institute\/}~361, no. 5 (2024): 106658.

\bibitem[\protect\citeauthoryear{Oliveira, Hsu, and Nunes}{Oliveira
  et~al.}{}]{OHN:2022}
T.~R. Oliveira, L.~Hsu, and E.~V.~L. Nunes.
\newblock ``Smooth sliding control to overcome chattering arising in classical
  {SMC} and super-twisting algorithm in the presence of unmodeled dynamics.''
\newblock {\it Journal of the Franklin Institute\/}~359, no. 2 (2022):
  1235--1256.

\bibitem[\protect\citeauthoryear{Hsu and Costa}{Hsu and Costa}{}]{HC:1990}
L.~Hsu, and R.~R. Costa. 1990.
\newblock ``A binary control approach to design globally exponentially stable
  adaptive systems.'' In {\it Proceedings of the 7th International Conference
  on Systems Engineering}, Las Vegas.

\bibitem[\protect\citeauthoryear{Hsu and Costa}{Hsu and Costa}{}]{HC:1994}
L.~Hsu, and R.~R. Costa.
\newblock ``{B-MRAC}: Global exponential stability with a new model reference
  adaptive controller based on binary control theory.''
\newblock {\it Control-Theory and Advanced Technology\/}~10, no. 4 (1994):
  649--668.

\bibitem[\protect\citeauthoryear{Yanque, Nunes, Costa, and Hsu}{Yanque
  et~al.}{}]{YNCH:2012}
I.~Yanque, E.~V.~L. Nunes, R.~R. Costa, and L.~Hsu. 2012.
\newblock ``Binary {MIMO} {MRAC} using a passifying multiplier -- a smooth
  transition to sliding mode control.'' In {\it Proceedings of the American
  Control Conference}, 1925--1930.
\newblock Montreal.

\bibitem[\protect\citeauthoryear{Costa and Hsu}{Costa and Hsu}{}]{CH:1991}
R.~R. Costa, and L.~Hsu.
\newblock ``Unmodeled dynamics in adaptive control systems revisited.''
\newblock {\it Systems \& Control Letters\/}~16, no. 5 (1991): 341--348.

\bibitem[\protect\citeauthoryear{Oliveira, Peixoto, and Nunes}{Oliveira
  et~al.}{}]{OPN:2016}
T.~R. Oliveira, A.~J. Peixoto, and E.~V.~L. Nunes.
\newblock ``Binary robust adaptive control with monitoring functions for
  systems under unknown high-frequency-gain sign, parametric uncertainties and
  unmodeled dynamics.''
\newblock {\it International Journal of Adaptive Control and Signal
  Processing\/}~30, no. 8--10 (2016): 1184--1202.

\bibitem[\protect\citeauthoryear{Teixeira, Oliveira, Costa, and Hsu}{Teixeira
  et~al.}{}]{TOCL:2021}
R.~B. Teixeira, T.~R. Oliveira, R.~R. Costa, and L.~Hsu.
\newblock ``Output-feedback binary adaptive control of {MIMO} systems using
  monitoring function.''
\newblock {\it Journal of the Franklin Institute\/}~358, no. 3 (2021):
  1715--1742.

\bibitem[\protect\citeauthoryear{Battistel, Oliveira, Rodrigues, and
  Fridman}{Battistel et~al.}{}]{BORF:2022}
A.~Battistel, T.~R. Oliveira, V.~H.~P. Rodrigues, and L.~Fridman.
\newblock ``Multivariable binary adaptive control using higher-order sliding
  modes applied to inertially stabilized platforms.''
\newblock {\it European Journal of Control\/}~63 (2022): 28--39.

\bibitem[\protect\citeauthoryear{Hoagg and Bernstein}{Hoagg and
  Bernstein}{}]{HB:2007}
J.~B. Hoagg, and D.~S. Bernstein.
\newblock ``Direct adaptive command following and disturbance rejection for
  minimum phase systems with unknown relative degree.''
\newblock {\it International Journal of Adaptive Control and Signal
  Processing\/}~21, no. 1 (2007): 49--75.

\bibitem[\protect\citeauthoryear{Rodrigues, Hsu, and Oliveira}{Rodrigues
  et~al.}{}]{RHO:2022}
V.~H.~P. Rodrigues, L.~Hsu, and T.~R. Oliveira. 2022.
\newblock ``Binary model reference adaptive control under disturbances.'' In
  {\it Proceedings of the 16th International Workshop on Variable Structure
  Systems (VSS)}, 109--114.
\newblock Rio de Janeiro.

\bibitem[\protect\citeauthoryear{Cao and Hovakimyan}{Cao and
  Hovakimyan}{}]{CH:2008}
C.~Cao, and N.~Hovakimyan.
\newblock ``{$\mathcal{L}_1$} adaptive controller for systems with unknown
  time-varying parameters and disturbances in the presence of non-zero
  trajectory initialization error.''
\newblock {\it International Journal of Control\/}~81, no. 7 (2008):
  1147--1161.

\bibitem[\protect\citeauthoryear{Stepanyan and Krishnakumar}{Stepanyan and
  Krishnakumar}{}]{SK:2010}
V.~Stepanyan, and K.~Krishnakumar. 2010.
\newblock ``Input and output performance of {M-MRAC} in the presence of bounded
  disturbances.'' In {\it Proceedings of the AIAA Guidance, Navigation, and
  Control Conference}, Paper AIAA 2010-7688.

\bibitem[\protect\citeauthoryear{Lee, Cichella, and Hovakimyan}{Lee
  et~al.}{}]{LCH:2019}
H.~Lee, V.~Cichella, and N.~Hovakimyan. 2019.
\newblock ``{$\mathcal{L}_1$} adaptive output feedback for non-square systems
  with arbitrary relative degree.'' arXiv:1901.07427.

\bibitem[\protect\citeauthoryear{Morse}{Morse}{}]{M:1992}
A.~S. Morse. 1992.
\newblock ``High-order parameter tuners for the adaptive control of linear and
  nonlinear systems.'' In {\it Systems, Models and Feedback: Theory and
  Applications}, edited by A.~Isidori and T.-J. Tarn,   339--364.
\newblock Boston: Birkh{\"a}user.

\bibitem[\protect\citeauthoryear{Nikiforov}{Nikiforov}{}]{N:1999}
V.~O. Nikiforov.
\newblock ``Robust high-order tuner of simplified structure.''
\newblock {\it Automatica\/}~35, no. 8 (1999): 1409--1415.

\bibitem[\protect\citeauthoryear{Gaudio, Annaswamy, Bolender, Lavretsky, and
  Gibson}{Gaudio et~al.}{}]{GABLG:2021}
J.~E. Gaudio, A.~M. Annaswamy, M.~A. Bolender, E.~Lavretsky, and T.~E. Gibson.
\newblock ``A class of high order tuners for adaptive systems.''
\newblock {\it IEEE Control Systems Letters\/}~5, no. 2 (2021): 391--396.

\bibitem[\protect\citeauthoryear{Costa}{Costa}{}]{C:2022}
R.~R. Costa. 2022.
\newblock ``Model-reference adaptive control with high-order parameter
  tuners.'' In {\it Proceedings of the American Control Conference}, 3370--3375.
\newblock Atlanta.

\bibitem[\protect\citeauthoryear{Costa}{Costa}{}]{C:2024}
R.~R. Costa.
\newblock ``Least-squares model-reference adaptive control with high-order
  parameter tuners.''
\newblock {\it Automatica\/}~163 (2024): 111544.

\bibitem[\protect\citeauthoryear{Dupuis and Nagurney}{Dupuis and
  Nagurney}{}]{DN:1993}
P.~Dupuis, and A.~Nagurney.
\newblock ``Dynamical systems and variational inequalities.''
\newblock {\it Annals of Operations Research\/}~44, no. 1 (1993): 7--42.

\bibitem[\protect\citeauthoryear{Edmond and Thibault}{Edmond and
  Thibault}{}]{ET:2005}
J.~F. Edmond, and L.~Thibault.
\newblock ``Relaxation of an optimal control problem involving a perturbed
  sweeping process.''
\newblock {\it Mathematical Programming\/}~104 (2005): 347--373.

\end{thebibliography}

\bmsubsection*{Author Biographies}

\begin{biography}{\includegraphics[width=75pt,height=100pt]{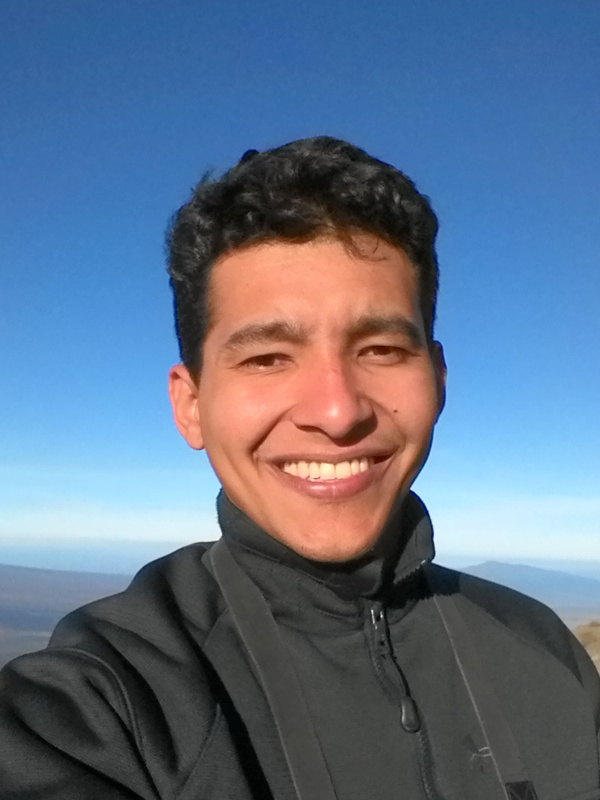}}
{\author{Victor Hugo Pereira Rodrigues} received the B.Sc. and M.Sc. degrees in Electronics Engineering from the State University of Rio de Janeiro (UERJ) in 2016 and 2018, respectively, and the D.Sc. degree in Electrical Engineering from the Federal University of Rio de Janeiro in 2022. In 2020, he received the FAPERJ Bolsa Nota 10 (Highest Rank Scholarship Prize). Since 2024, he has been an Associate Professor at UERJ.}
\end{biography}

\begin{biography}{\includegraphics[width=75pt,height=100pt]{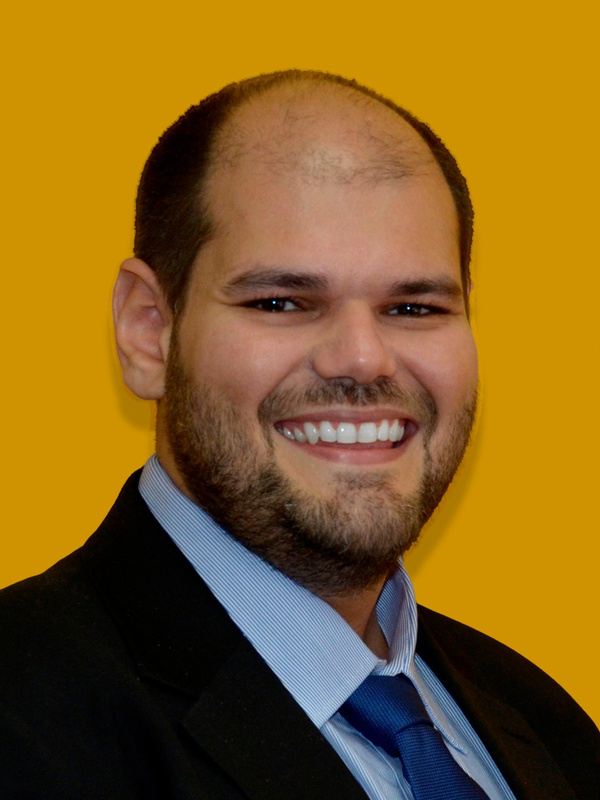}}
{\author{Tiago Roux Oliveira} (Senior Member, IEEE) is a Professor at UERJ and the author of over 300 publications, including the SIAM book \textit{Extremum Seeking through Delays and PDEs} (2022). He chaired the IFAC TC on Adaptive and Learning Systems (2020--2026) and was President of the Brazilian Society of Automatics (2023--2025). He received the 2021 IEEE TCST Outstanding Paper Award.}
\end{biography}

\end{document}